\documentclass[11pt,a4paper]{article}
\usepackage[a4paper,margin=1in]{geometry}
\usepackage[T1]{fontenc}
\usepackage{lmodern}
\usepackage{amsmath,amssymb,amsthm,mathtools,mathrsfs}
\usepackage{microtype,booktabs,array}
\usepackage{needspace}
\usepackage{float}
\input{glyphtounicode}
\usepackage[numbers,sort&compress]{natbib}
\usepackage{xcolor}
\usepackage{hyperref}
\hypersetup{
    colorlinks=true,
    linktoc=all,
    linkcolor=red,
    citecolor=blue,
    pdftitle={Ramsey numbers for color-avoiding monotone paths},
    pdfauthor={Qizhong Lin and Lin Niu},
    pdfsubject={Tower heights and exponents for color-avoiding monotone paths},
    pdfkeywords={Ramsey theory, monotone paths, color avoidance, Cartesian trees, stepping-up}
}
\allowdisplaybreaks[2]
\newtheorem{theorem}{Theorem}[section]
\newtheorem{lemma}[theorem]{Lemma}
\newtheorem{proposition}[theorem]{Proposition}
\newtheorem{corollary}[theorem]{Corollary}
\newtheorem{conjecture}{Conjecture}[section]
\theoremstyle{definition}
\newtheorem{definition}[theorem]{Definition}
\newtheorem{problem}{Problem}[section]
\theoremstyle{remark}\newtheorem{remark}[theorem]{Remark}
\newcommand{\CT}{\operatorname{CT}}
\newcommand{\inc}{\operatorname{inc}}
\newcommand{\Sh}{\operatorname{Sh}}
\newcommand{\Sk}{\mathcal S}
\newcommand{\twr}{\mathrm{twr}}
\newcommand{\Trees}{\mathcal T}
\newcommand{\TreeGraph}{\mathcal O}
\newcommand{\Cat}{\mathrm{Cat}}

\title{Ramsey numbers for color-avoiding monotone paths\thanks{Center for Discrete Mathematics, Fuzhou University, Fuzhou 350108, China. Email: \texttt{linqizhong@fzu.edu.cn}, \texttt{1539166573@qq.com}. Supported in part by National Key R\&D Program of China (Grant No.~2023YFA1010202) and NSFC (No.~12571361).}}
\author{Qizhong Lin \quad and \quad Lin Niu}
\date{}
\begin{document}
\maketitle

\begin{abstract}
The classical monotone subsequence theorem of Erd\H{o}s
and Szekeres can be viewed as a Ramsey-type result for
monochromatic monotone paths in ordered graphs. We study
a color-avoiding generalization to ordered hypergraphs.
Let $N_k(n;q,p)$ be the least $N$ such that every
$q$-coloring of the $k$-element subsets of $[N]$ contains
an $n$-edge tight monotone path using at most $p$ colors.
For fixed integers $k\ge2$ and $q>p\ge1$, write
$k-1=p(s-1)+r$ with $1\le r\le p$, so that
$s=\lceil(k-1)/p\rceil$. We prove that $N_k(n;q,p)$
has tower height exactly $s$. The key step is the lower
bound $N_k(n;p+1,p)\ge\twr_s(\Omega(n))$, where
$\twr_1(x)=x$ and $\twr_{j+1}(x)=2^{\twr_j(x)}$.
This confirms a conjecture of Choi, Lee, and Tran.

We further determine the order of growth of $N_k(n;q,p)$
for a wide range of parameters. For every $s\ge3$, we prove
that $N_k(n;p+1,p)=\twr_s(\Theta(n^r))$.
More generally, writing $D=\binom{q-p+r}{r}$, we show that
$N_k(n;q,p)\le\twr_s(O(n^{D-1}))$ for every $s\ge2$.
For $s\ge3$, we establish a matching lower bound whenever
$s+r\ge p+1$ or $q$ is sufficiently large in terms of $p$.
In the polynomial range $s=1$, we prove that
$N_k(n;q,p)=\Theta(n^b)$ whenever there exists a Steiner
system $S(k-1,p,q)$ with $b$ blocks.
In particular, $N_k(n;k,k-1)=\Theta(n^k)$ for every fixed
$k\ge2$. The first nontrivial case, $N_3(n;3,2)=\Theta(n^3)$,
answers a question of Mulrenin, Pohoata, and Zakharov.
\end{abstract}

\section{Introduction}\label{sec:introduction}

In 1935, Erd\H{o}s and Szekeres~\cite{ES} proved the monotone
subsequence theorem and the cup--cap theorem, both of which
admit interpretations in terms of monochromatic paths.
For a sequence of distinct real numbers, color pairs according
to whether they increase or decrease. For planar points in
general position with distinct $x$-coordinates, color triples
by their left-to-right orientation. Monotone subsequences
are characterized by monochromatic consecutive pairs, and
cups and caps by monochromatic consecutive triples.

Seidenberg~\cite{Seidenberg} gave a short proof of the monotone
subsequence theorem by assigning to each term the pair of lengths
of the longest increasing and decreasing subsequences ending
there and observing that these pairs are distinct.
Chv\'atal and Koml\'os~\cite{CK} generalized the cup--cap
theorem by replacing geometric slopes with arbitrary real
weights on pairs of an ordered set.

A common framework is obtained by considering arbitrary colorings
of all $k$-subsets of an ordered vertex set.
For $k\ge2$, the \emph{tight monotone path} $P_n^{(k)}$ has
ordered vertices $v_1<v_2<\cdots<v_{n+k-1}$ and edges
$\{v_i,v_{i+1},\ldots,v_{i+k-1}\}$ for $1\le i\le n$.
Thus its length $n$ counts edges. Write $[N]=\{1,\ldots,N\}$,
and let $\binom{[N]}{k}$ denote the family of all $k$-element
subsets of $[N]$. Let $N_k(n;q)$ be the least $N$ such that every
$q$-coloring of $\binom{[N]}{k}$ contains a monochromatic
$P_n^{(k)}$. 

For $k=2$, a standard extension of the Erd\H{o}s--Szekeres
monotone subsequence argument gives $N_2(n;q)=n^q+1$.
For $k=3$, Fox, Pach, Sudakov, and Suk~\cite[Theorem~1.1]{FPSS}
observed that the classical cup--cap argument of Erd\H{o}s
and Szekeres~\cite{ES} extends to arbitrary two-colorings
of triples, yielding
\[
 N_3(n;2)=\binom{2n}{n}+1.
\]
Thus, even for two colors, passing from pairs to triples
changes the growth from polynomial to exponential.
More generally, Fox et al.~\cite{FPSS} determined the tower
height of $N_k(n;q)$ for every fixed $k\ge3$ and $q\ge2$.
Writing $\twr_1(x)=x$ and $\twr_{j+1}(x)=2^{\twr_j(x)}$, they proved that
\[
 \twr_{k-1}(c_{k,q}n^{q-1})\le N_k(n;q)
 \le \twr_{k-1}(C_{k,q}n^{q-1}\log n)
\]
for some $c_{k,q},C_{k,q}>0$ and all sufficiently large $n$.

Moshkovitz and Shapira~\cite{MS} subsequently removed the
logarithmic factor in the upper bound by relating these Ramsey
numbers to iterated order ideals. An \emph{order ideal} of a
poset $P$ is a subset $I\subseteq P$ such that $x\le y$ and
$y\in I$ imply $x\in I$. Let $J(P)$ denote the poset of
all order ideals of $P$, ordered by inclusion. Set $Q_2=[n]^q$
with the coordinatewise order ($x\le y$ if and only if
$x_i\le y_i$ for all $i\in[q]$), and define $Q_{j+1}=J(Q_j)$
for $j\ge2$. They proved that $N_k(n;q)=|Q_k|+1$, which
yields, for fixed $k\ge3$ and $q\ge2$,
\begin{equation}\label{MS-b}
 N_k(n;q)=\twr_{k-1}\bigl(\Theta(n^{q-1})\bigr).
\end{equation}

In this paper, we study the corresponding color-avoiding problem.
For $q>p\ge1$, let $N_k(n;q,p)$ be the least $N$ such that every
$q$-coloring of $\binom{[N]}{k}$ contains a copy of $P_n^{(k)}$ using at most $p$ colors on its edges.
Thus the monochromatic case is \[N_k(n;q,1)=N_k(n;q).\]

The numbers $N_k(n;q,p)$ are clearly nondecreasing in $n$
and $q$. To see monotonicity in $k$, consider a $q$-coloring
of $\binom{[N]}{k}$ with no $n$-edge tight monotone path
using at most $p$ colors. Color each $(k+1)$-tuple by the
color of its first $k$ entries. The new coloring has the
same avoidance property, since deleting the last vertex of
such a path would give a path of the same length and color
sequence in the original coloring. Hence
$N_{k+1}(n;q,p)\ge N_k(n;q,p)$.

Partition the \(q\) colors into \(\lceil q/p\rceil\) sets of size \(\le p\). For any \(q\)-coloring of \(\binom{[N]}{k}\), recolor each edge by its set's index. If \(N\ge N_k(n;\lceil q/p\rceil)\), the resulting coloring has a monochromatic \(P_n^{(k)}\); its edges lie in one color set, so use at most \(p\) colors.
This gives the natural upper bound
\[
 N_k(n;q,p)\le N_k(n;\lceil q/p\rceil).
\]
However, this bound is far from optimal in general,
even in terms of the tower height.

Even in the simplest nontrivial case $k=2$, $q=3$, and
$p=2$, improving the natural upper bound
$N_2(n;3,2)\le N_2(n;2)=n^2+1$ is a difficult problem.
Loh~\cite{Loh} described a standard construction giving
$N_2(n;3,2)\ge\lfloor\sqrt n\rfloor^3+1$ and obtained a
slightly subquadratic upper bound using the triangle removal
lemma. Gowers and Long~\cite{GL} subsequently improved the
upper bound to $O(n^{2-\varepsilon})$ for some absolute
constant $\varepsilon>0$ and conjectured that the exponent
$3/2$ is optimal. Very recently, Heugh~\cite{Heu} reported
a proof of this conjecture, giving
$N_2(n;3,2)\le n^{3/2}+1$, in a preprint accompanied by
a Lean~4 formalization.

In higher uniformities, allowing more colors on the path can change
the tower height itself. Mulrenin, Pohoata, and Zakharov~\cite{MPZ}
showed that for $p>q/2$ and $k\ge3$, the tower height in the
monochromatic upper bound can be reduced by one. In particular,
they obtained a polynomial upper bound in uniformity three.
Choi, Lee, and Tran~\cite{CLT} subsequently proved that for fixed
$q>p\ge2$ and $k\ge2$,
\begin{equation}\label{eq:known-upper}
 N_k(n;q,p)\le \twr_{\lceil(k-1)/p\rceil}(n^{q^p})
\end{equation}
for all sufficiently large $n$. For $2\le p\le q/2$, taking $k=3$
gives $N_3(n;q,p)\le n^{q^p}$, whereas~\eqref{MS-b} gives
$N_3(n;\lceil q/p\rceil)=2^{\Theta(n^{\lceil q/p\rceil-1})}$.
Thus their upper bound also answers the question raised
in~\cite{MPZ} about the relative growth of these two functions.

For $q$ sufficiently large in terms of $p$, Choi, Lee, and
Tran~\cite{CLT} determined the tower height of $N_k(n;q,p)$
by proving a matching lower bound in terms of tower height.
Whether the same tower height persists for every $q>p$
remained open.

\begin{conjecture}[Choi, Lee, and Tran {\cite{CLT}}]\label{conj:clt}
For each integer $p\ge1$, there exists $c_p>0$ such that, for every
fixed integer $k\ge2$ and all sufficiently large $n$,
\begin{equation}\label{eq:CLT-conjecture}
 N_k(n;p+1,p)\ge \twr_{\lceil(k-1)/p\rceil}(n^{c_p}).
\end{equation}
\end{conjecture}

For $k\le p+1$, the conjecture follows from
$N_k(n;p+1,p)\ge n+k-1$, since the tower height is one.
For $p=1$ and $k\ge3$, it follows from~\eqref{MS-b}. Thus it remains to consider $p\ge2$
and $k\ge p+2$.

\subsection{Main results}

For integers $p\ge1$ and $k\ge2$, write $k-1$ uniquely in the form
\begin{equation}\label{eq:height-residue}
 k-1=p(s-1)+r, \qquad 1\le r\le p,
\end{equation}
so that $s=\lceil(k-1)/p\rceil$.

Our first result confirms Conjecture~\ref{conj:clt}, with a linear argument in the tower.

\begin{theorem}\label{thm:all-lower}
For fixed integers $p\ge1$ and $k\ge2$, there exists $c>0$
depending only on $p$ and $k$ such that, for all sufficiently
large $n$,
\( N_k(n;p+1,p)\ge \twr_s(cn).\)
\end{theorem}

The main challenge in proving Theorem~\ref{thm:all-lower}
is to carry out the stepping-up argument using only $p+1$
colors. We encode local patterns by Cartesian trees.
In the overlap multigraph of these trees, we use potentials
to bound the number of steps outside short cycles and
colorings of smaller uniformity to control the length of
each run along a short cycle. Further refinements of this
construction yield the sharp exponents in Theorem~\ref{thm:matching}.

By monotonicity in $q$, the lower bound in
Theorem~\ref{thm:all-lower} extends to every $q>p$.
Combining this with the upper bound of Choi, Lee, and
Tran~\eqref{eq:known-upper} for $p\ge2$ and the monochromatic
bounds~\eqref{MS-b} and $N_2(n;q)=n^q+1$ for $p=1$,
we obtain the following corollary, which determines the
tower height of $N_k(n;q,p)$.

\begin{corollary}\label{cor:all-height}
For fixed integers $q>p\ge1$ and $k\ge2$, there exist $c,C>0$
depending only on $p,q,k$ such that, for all sufficiently large $n$,
\( \twr_s(cn)\le N_k(n;q,p)\le \twr_s(n^C).\)
\end{corollary}

Having determined the tower height, we turn to the exponent
of $n$ in the argument of $\twr_s$. We first consider the range
$k\ge p+2$, where $s\ge2$, and then treat the polynomial
range $2\le k\le p+1$ separately.

For $s\ge2$, put
\begin{equation}\label{eq:D}
 D=\binom{q-p+r}{r}.
\end{equation}
For $p\ge2$, our next result improves the exponent $q^p$
in~\eqref{eq:known-upper} to $D-1$, which depends on the
position of $k$ within each interval of fixed tower height.

\begin{theorem}\label{thm:general-upper}
For fixed integers $q>p\ge1$ and $k\ge p+2$, let $s$, $r$,
and $D$ be as in~\eqref{eq:height-residue} and~\eqref{eq:D}.
Then
\( N_k(n;q,p)\le \twr_s\bigl(O(n^{D-1})\bigr).\)
\end{theorem}

For $p=1$, we have $D-1=q-1$, recovering the exponent
in the classical monochromatic bound~\eqref{MS-b}.
For $p\ge2$ and $q=p+1$, we have $D-1=r$, so the exponent
$(p+1)^p$ in~\eqref{eq:known-upper} is reduced to $r$.

We next show that the exponent $D-1$ is sharp when
$q=p+1$ for every tower height $s\ge3$, or
equivalently, for every $k\ge2p+2$. We also establish
matching lower bounds for a wide range of larger values of $q$.

\begin{theorem}\label{thm:matching}
Let $p\ge2$ and $k\ge2p+2$ be fixed integers, and let
$s$ and $r$ be as in~\eqref{eq:height-residue}.

\begin{enumerate}
\item[\textup{(i)}] We have
\( N_k(n;p+1,p)=\twr_s\bigl(\Theta(n^r)\bigr).\)

\item[\textup{(ii)}] There exists an integer $q_0(p)$
depending only on $p$ such that, for every fixed integer
$q>p$ satisfying either $s+r\ge p+1$ or $q\ge q_0(p)$,
we have
\( N_k(n;q,p)=\twr_s\bigl(\Theta(n^{D-1})\bigr),\)
where $D$ is defined in~\eqref{eq:D}.
\end{enumerate}
\end{theorem}

For $q=p+1$, the exponent of $n$ in the argument of $\twr_s$
runs through $1,2,\ldots,p$ at each height $s\ge3$,
returning to $1$ whenever the tower height increases.
At these heights, monotonicity in $q$ extends the lower bound
$\twr_s(\Omega(n^r))$ to every $q>p$.

For sufficiently large $q$ in terms of $p$, Choi, Lee,
and Tran~\cite{CLT} determined the tower height.
Theorem~\ref{thm:matching}(ii) further determines the
optimal exponent at every height $s\ge3$ in this range.
For $s\ge3$ with $s+r\ge p+1$, the same conclusion holds
for every $q>p$.

At height two, corresponding to $p+2\le k\le2p+1$,
the optimal exponent remains open in general. At the
lower endpoint $k=p+2$, however, we have $r=1$.
Combining Theorems~\ref{thm:all-lower}
and~\ref{thm:general-upper} gives the following corollary.

\begin{corollary}\label{cor:height-two}
For every fixed integer $k\ge3$,
\( N_k(n;k-1,k-2)=2^{\Theta(n)}.\)
\end{corollary}

Finally, we consider the polynomial range
$2\le k\le p+1$, corresponding to $s=1$.
Here the exponents in our bounds are closely related
to covering designs. For $2\le k\le p+1$, let $C(q,p,k-1)$
denote the minimum size of a family of $p$-subsets of
$[q]$ such that every $(k-1)$-subset of $[q]$ is contained
in a member of the family. Since each $p$-subset of $[q]$ contains exactly
$\binom{p}{k-1}$ subsets of size $k-1$, we have
\[
 C(q,p,k-1)\ge
 {\binom{q}{k-1}}\bigg/{\binom{p}{k-1}}.
\]
Equality holds whenever there exists a Steiner system
$S(k-1,p,q)$, that is, a family of $p$-subsets of $[q]$
in which every $(k-1)$-subset of $[q]$ is contained in
exactly one member.

The following theorem gives polynomial upper and lower bounds
that match whenever a Steiner system exists.
\begin{theorem}\label{thm:poly-general}
For fixed integers $q>p\ge1$ and $2\le k\le p+1$,
\[
 \Omega\left(n^{\binom q{k-1}/\binom p{k-1}}\right)
 \le N_k(n;q,p)
 \le O\left(n^{C(q,p,k-1)}\right).
\]
In particular, whenever a Steiner system $S(k-1,p,q)$ exists, we have
\[
  N_k(n;q,p)=\Theta\left(n^{\binom q{k-1}/\binom p{k-1}}\right).
\]

\end{theorem}

At the endpoint $k=p+1$, taking $q=k$ gives the following
corollary.

\begin{corollary}\label{cor:A3}
For each fixed integer $k\ge2$, we have
\( N_k(n;k,k-1)=\Theta(n^k).\)
\end{corollary}

In particular, the case $k=3$ settles the question raised by
Mulrenin, Pohoata, and Zakharov~\cite{MPZ} concerning the
order of growth of $N_3(n;3,2)$.

\medskip

Section~\ref{sec:prelim} introduces the rank criterion and
the order-ideal lemma and uses them to prove
Theorem~\ref{thm:general-upper}. Section~\ref{sec:poly}
treats the polynomial case. Sections~\ref{sec:rigidity} and~\ref{sec:lower}
study short cycles in the overlap multigraph, prove
Theorem~\ref{thm:all-lower}, and establish the general stepping-up
lemma. Sections~\ref{sec:sharp} and~\ref{sec:palette} prove
parts~\textup{(i)} and~\textup{(ii)} of Theorem~\ref{thm:matching},
and Section~\ref{sec:remarks} concludes with open problems.

\section{Reduction tools and a unified upper bound}\label{sec:prelim}

This section collects the two reduction tools and then proves a unified upper bound. 
We first record the rank criterion (Lemma~\ref{lem:rank}) for the
existence of a $q$-coloring of $\binom{[N]}k$ with no $n$-edge
tight monotone path using at most $p$ colors.
The order-ideal lemma (Lemma~\ref{lem:poset-bound}) bounds $N$
in terms of iterated order ideals of a finite poset $P$ whenever
a map $f\colon\binom{[N]}d\to P$ satisfies $f(Y)\not\le f(X)$
for every shift $X\to Y$.

We use the following notation throughout. 
Write $[N]_0=\{0,\ldots,N-1\}$, and for a finite set $X$ write
$[N]_0^X$ for the set of vectors with coordinates indexed by $X$
and entries in $[N]_0$. Identify each subset of an ordered set
with its increasing tuple. Colorings need not be
surjective. All logarithms are to base two. Unless otherwise
specified, we compare vectors coordinatewise. We write
$\Cat_j=\frac{1}{j+1}\binom{2j}{j}$ for the $j$th Catalan number.

\subsection{Longest paths}

For $d\ge1$, let $\Sh_d(N)$ be the directed graph whose vertices
are the increasing $d$-tuples from $[N]$ and whose edges are the
\emph{shifts}
\[
 (x_1,\ldots,x_d)\longrightarrow(x_2,\ldots,x_{d+1})
 \qquad (x_1<\cdots<x_{d+1}).
\]
Each $k$-set determines a shift of $(k-1)$-tuples, and consecutive
edges of a tight monotone path give consecutive shifts.
For vectors $x,y$ indexed by the same finite set, write
\[\inc(x,y)=|\{i:x_i<y_i\}|.\]

The longest-path argument of~\cite[proof of Theorem~5.3]{MPZ}
translates the coloring problem into a condition on rank vectors
at consecutive $(k-1)$-tuples.
For $q>p\ge1$, let $\mathcal A=\binom{[q]}{p}$ be the family
of all allowed sets of $p$ colors.

\begin{lemma}\label{lem:rank}
Let $q>p\ge1$, $k\ge2$, and $N,n\ge1$ be integers. There exists a
$q$-coloring of $\binom{[N]}k$ with no $n$-edge tight monotone path
using at most $p$ colors if and only if there is a map
$\lambda\colon\binom{[N]}{k-1}\to[n]_0^{\mathcal A}$ such that
every shift $X\to Y$ admits a color $a\in[q]$ satisfying
\[
 \lambda_A(Y)>\lambda_A(X)\qquad
 \text{for all }A\in\mathcal A\text{ with }a\in A.
\]
When $q=p+1$, indexing the coordinate for each $A\in\mathcal A$ by
the unique color missing from $A$ gives the equivalent condition
$\inc(\lambda(X),\lambda(Y))\ge p$ on every shift $X\to Y$.
\end{lemma}

\begin{proof}
Suppose first that such a coloring exists. For each $A\in\mathcal A$
and each $(k-1)$-tuple $X$, define $\lambda_A(X)$ to be the maximum
number of edges in a tight monotone path ending at $X$ whose edge
colors all belong to $A$. We allow the zero-edge path at $X$. By
hypothesis, every such path has fewer than $n$ edges, so
$\lambda_A(X)\in[n]_0$.

Consider a shift $X\to Y$, and let $a$ be the color of the $k$-set
$X\cup Y$. For every $A\in\mathcal A$ containing $a$, appending
$X\cup Y$ to a longest $A$-colored path ending at $X$ yields an
$A$-colored path ending at $Y$. Hence $\lambda_A(Y)\ge\lambda_A(X)+1$.

Conversely, suppose a map $\lambda$ with the stated property exists.
Color each $k$-set by a color $a\in[q]$ witnessing the condition on
its shift. Along any tight monotone path using at most $p$ colors,
choose a $p$-set $A\in\mathcal A$ containing all edge colors of the
path. Because each edge color belongs to $A$, the coordinate
$\lambda_A$ strictly increases at every step. Since $\lambda_A$
takes values in $[n]_0$, the path has at most $n-1$ edges.

When $q=p+1$, index each coordinate by the unique color $c$
omitted from the corresponding $p$-set. A color $a$ is valid
on the shift $X\to Y$ exactly when all coordinates $c\ne a$
strictly increase. Thus a valid color exists if and only if
$\inc(\lambda(X),\lambda(Y))\ge p$. If exactly one coordinate
fails to increase, its index is the only possible choice of color
(Figure~\ref{fig:rank-coloring}). If all coordinates increase,
any color works.
\end{proof}

In particular, in the first direction above, applying the single-step
bound $\lambda_A(Y)\ge\lambda_A(X)+1$ repeatedly along $t$
successive shifts from $X$ to $Y$ whose colors all lie in $A$ gives
\begin{equation}\label{eq:palette-shifts}
 \lambda_A(Y)\ge\lambda_A(X)+t.
\end{equation}

\begin{figure}[!t]
\centering
\small
\[
\begin{array}{@{}r@{\;}c@{}c@{}c@{}c@{}c@{}c@{}c@{}}
X_i: \quad
  & (1,2,3,4) &&
    (2,3,4,5) &&
    (3,4,5,6) &&
    (4,5,6,7)
    \\[7pt]
\text{edge}: \quad
  && \underset{\textcolor{red}{\text{color }1}}{\{1,2,3,4,5\}}
  && \underset{\textcolor{red}{\text{color }2}}{\{2,3,4,5,6\}}
  && \underset{\textcolor{red}{\text{color }3}}{\{3,4,5,6,7\}}
  &
    \\[8pt]
\lambda(X_i): \quad
  & \textcolor{blue}{(0,0,0,{0})}
  & \longrightarrow
  & \textcolor{blue}{(0,1,1,{1})}
  & \longrightarrow
  & \textcolor{blue}{(1,0,2,{2})}
  & \longrightarrow
  & \textcolor{blue}{(2,1,0,{3})}
\end{array}
\]
\caption{Example for $p=3$ and $k=5$. Each edge $X_i\cup X_{i+1}$
receives color $i$ since only the $i$th coordinate fails
to increase. The path avoids color~$4$, so the 4th
coordinate increases at every step.}
\label{fig:rank-coloring}
\end{figure}

\subsection{Order ideals}

Recall that $J(P)$ is the poset of order ideals of $P$ ordered
by inclusion. Put $J^0(P)=P$ and $J^{j+1}(P)=J(J^j(P))$ for
$j\ge0$. The next lemma uses the argument of Moshkovitz and
Shapira~\cite[proof of Lemma~3.2]{MS} to bound the number of
vertices by counting iterated order ideals.

\begin{lemma}\label{lem:poset-bound}
Let $P$ be a finite poset and let $d,N\ge1$ be integers. If a map
$f\colon\binom{[N]}d\to P$ satisfies $f(Y)\not\le f(X)$ for every
shift $X\to Y$, then
\(
 N\le |J^{d-1}(P)|.
\)
\end{lemma}

\begin{proof}
We proceed by induction on $d$. For $d=1$, the hypothesis ensures that $f$ is
injective, so $N\le|P|=|J^0(P)|$. For $d\ge2$, assign to each
$(d-1)$-tuple $K\in\binom{[N]}{d-1}$ the order ideal
\[
 F(K)=\{z\in P:z\le f(i,K)\text{ for some }i<\min K\}\in J(P),
\]
where $(i,K)$ denotes the $d$-tuple obtained by prepending $i$ to
$K$. For any shift $K\to L$, let $I=K\cup L$. Writing
$I=(\min K,L)$ with $\min K<\min L$ shows that $f(I)\in F(L)$.
On the other hand, if $f(I)\in F(K)$, then $f(I)\le f(i,K)$ for
some $i<\min K$, contradicting the hypothesis on the shift
$(i,K)\to I$. Thus $F(L)\nsubseteq F(K)$ for every shift $K\to L$,
and the induction hypothesis applied to $F\colon\binom{[N]}{d-1}\to J(P)$
gives $N\le|J^{d-2}(J(P))|=|J^{d-1}(P)|$.
\end{proof}

\subsection{A unified upper bound}\label{sec:upper}

For the upper bounds in Theorems~\ref{thm:general-upper} and
\ref{thm:poly-general}, we group the vertices into blocks and
use Lemma~\ref{lem:rank} to assign a vector to each $s$-tuple
of blocks. At least one coordinate increases on each shift,
so we can apply Lemma~\ref{lem:poset-bound} to the resulting
vectors.

To make this precise, put
\[
 b=\min\{p,k-1\},\qquad m=\lceil n/b\rceil.
\]
With \(s\) and \(r\) as in~\eqref{eq:height-residue}, we have
\(k-1=b(s-1)+r\), since either \(b=p\) or \(s=1\) and
\(b=r=k-1\).

Let $\mathcal F\subseteq\mathcal A$ be a family such that every
$b$-subset of $[q]$ is contained in some member of $\mathcal F$.
Consider the grid $[m]_0^{\mathcal F}$ with the coordinatewise
order, where each vector $z=(z_A)_{A\in\mathcal F}$ has one
coordinate for each $A\in\mathcal F$.

The vertices in any $s$ blocks form a tight monotone path
of $sb-(k-1)=b-r$ edges. Its colors are therefore contained
in some $(b-r)$-subset $B$ of $[q]$. We shall retain only
the coordinates indexed by sets $A\in\mathcal F$ containing
$B$ and set all other coordinates to zero. As $B$ varies,
the resulting vectors lie in the subposet
\[
 P=\bigcup_{B\in\binom{[q]}{b-r}}
 \bigl\{z\in[m]_0^{\mathcal F}:z_A=0
       \text{ whenever } B\nsubseteq A\bigr\}.
\]
Thus $P$ is a union of coordinate faces, each with a free
coordinate for every $A\in\mathcal F$ containing $B$.

When $k\ge p+2$, we have $b=p$, hence
$\mathcal F=\mathcal A$. Each face is indexed by a $(p-r)$-set $B$ and has exactly
$\binom{q-p+r}{r}=D$ free coordinates; we denote this $P$
by $\Sk_{q,p,r}(m)$. When $2\le k\le p+1$, we have $b=r$,
so $B=\varnothing$ and $P=[m]_0^{\mathcal F}$.

\begin{theorem}\label{thm:skeleton-upper}
Let $q>p\ge1$, $k\ge2$, and $n\ge1$ be integers. For every family
$\mathcal F\subseteq\binom{[q]}p$ covering all $b$-subsets of
$[q]$, with $b,m,P$ as above,
\[
 N_k(n;q,p)\le b\bigl(|J^{s-1}(P)|+1\bigr).
\]
In particular, for $k\ge p+2$ we have $m=\lceil n/p\rceil$ and
\begin{equation}\label{eq:finite-upper}
 N_k(n;q,p)\le
 p\left(\left|J^{s-1}\bigl(\Sk_{q,p,r}(m)\bigr)\right|+1\right).
\end{equation}
\end{theorem}

\begin{proof}
Suppose that a $q$-coloring of $\binom{[bN]}{k}$ contains no
$n$-edge tight monotone path using at most $p$ colors. Let
$\lambda\colon\binom{[bN]}{k-1}\to[n]_0^{\mathcal A}$ be the
rank map given by Lemma~\ref{lem:rank}. Partition $[bN]$ into
$N$ consecutive blocks of size $b$. We construct a map
$f\colon\binom{[N]}s\to P$ satisfying $f(I')\not\le f(I)$
for every shift $I\to I'$.

For each $s$-tuple $I$ of block indices, list the vertices
in its blocks as $z_1<\cdots<z_{sb}$. Since $k-1=sb-(b-r)$,
these vertices form a tight monotone path of $b-r$ edges
ending at $Y(I)=(z_{b-r+1},\ldots,z_{sb})$.
Choose a $(b-r)$-set $B(I)\subseteq[q]$ containing all
colors of this path, with $B(I)=\varnothing$ when $b=r$.
For $A\in\mathcal F$, define
\[
 f_A(I)=
 \begin{cases}
 \lfloor\lambda_A(Y(I))/b\rfloor,&B(I)\subseteq A,\\
 0,&\text{otherwise}.
 \end{cases}
\]
Since $\lfloor(n-1)/b\rfloor=m-1$, the vector
$f(I)=(f_A(I))_{A\in\mathcal F}$ lies in $P$.

Now consider a shift $I\to I'$. In the ordered union of
the corresponding $s+1$ blocks, we have
\[
 Y(I)=(z_{b-r+1},\ldots,z_{sb}),\qquad
 Y(I')=(z_{2b-r+1},\ldots,z_{(s+1)b}).
\]
Thus $b$ successive shifts take $Y(I)$ to $Y(I')$.
After the first $r$ shifts, the current tuple starts at
position $(b-r+1)+r=b+1$, the first position in the blocks
of $I'$. Hence the last $b-r$ shifts correspond precisely
to the edges used to define $B(I')$.

The union of $B(I')$ and the colors of the first $r$ shifts
has size at most $b$. Since $\mathcal F$ covers every
$b$-subset of $[q]$, some $A\in\mathcal F$ contains this
union. Thus all $b$ shifts have colors in $A$, so
\eqref{eq:palette-shifts} gives
$\lambda_A(Y(I'))\ge\lambda_A(Y(I))+b$.
Since $B(I')\subseteq A$, we obtain
\[
 f_A(I')=\left\lfloor\frac{\lambda_A(Y(I'))}{b}\right\rfloor
 \ge\left\lfloor\frac{\lambda_A(Y(I))}{b}\right\rfloor+1
 \ge f_A(I)+1.
\]
Thus $f(I')\not\le f(I)$. Lemma~\ref{lem:poset-bound} with
$d=s$ gives $N\le |J^{s-1}(P)|$, proving the first assertion.
The second follows by taking $b=p$ and $P=\Sk_{q,p,r}(m)$.
\end{proof}

\begin{proof}[Proof of Theorem~\ref{thm:general-upper}]
Since $k\ge p+2$, we have $s\ge2$ and $b=p$.
Each face of $\Sk_{q,p,r}(m)$ is indexed by a $(p-r)$-set
$B$ and has $D=\binom{q-p+r}{r}$ free coordinates, one for
each $p$-subset of $[q]$ containing $B$.

Since $q>p$ and $r\ge1$, we have $D\ge r+1\ge2$.
On each of the $\binom{q}{p-r}$ faces, fixing $D-2$ free
coordinates partitions the face into $m^{D-2}$ two-dimensional
slices, each isomorphic to $[m]_0^2$. An order ideal of
$\Sk_{q,p,r}(m)$ is uniquely determined by its restrictions
to these slices, each of which is an order ideal of $[m]_0^2$.
There are $\binom{2m}{m}$ such ideals, corresponding to
lattice paths with $m$ right steps and $m$ down steps.
Counting the choices for all slices independently gives
\begin{equation}\label{eq:skeleton-count}
 \left|J\bigl(\Sk_{q,p,r}(m)\bigr)\right|
 \le \binom{2m}{m}^{\binom{q}{p-r}m^{D-2}}
 \le 2^{2\binom{q}{p-r}m^{D-1}}.
\end{equation}

Since $m=\lceil n/p\rceil$, this gives
$|J(\Sk_{q,p,r}(m))|\le 2^{O(n^{D-1})}$.
Each of the remaining $s-2$ iterations of $J$ increases
the tower height by at most one, as $|J(P)|\le 2^{|P|}$
for every finite poset $P$. Hence~\eqref{eq:finite-upper}
gives $N_k(n;q,p)\le \twr_s\bigl(O(n^{D-1})\bigr)$.
\end{proof}

\section{The polynomial case}\label{sec:poly}

This section proves Theorem~\ref{thm:poly-general}. The upper bound
follows directly from the unified upper bound of
Section~\ref{sec:prelim}, while the lower bound is obtained by an
iterated doubling construction.

\begin{proof}[Proof of Theorem~\ref{thm:poly-general}]
For the upper bound, let $\mathcal F\subseteq\binom{[q]}p$
be a family of minimum size covering all $(k-1)$-subsets
of $[q]$, so that $|\mathcal F|=C(q,p,k-1)$.
Since $s=1$ and $b=r=k-1$, we have
$P=[m]_0^{\mathcal F}$ with $m=\lceil n/(k-1)\rceil$.
As $J^0(P)=P$, Theorem~\ref{thm:skeleton-upper} gives
\[
 N_k(n;q,p)\le
 (k-1)\left(
 \left\lceil\frac{n}{k-1}\right\rceil^{C(q,p,k-1)}+1
 \right).
\]

For the lower bound, we use a doubling construction.
Let $\mathcal H$ be a $q$-colored ordered complete
$k$-uniform hypergraph. For each $A\in\binom{[q]}p$, let
$v_A(\mathcal H)$ be the maximum number of vertices in an
increasing sequence whose consecutive $k$-term blocks all
have colors in $A$. Sequences of fewer than $k$ vertices
satisfy this condition vacuously.

For each $(k-1)$-set $S=\{c_1<\cdots<c_{k-1}\}\subseteq[q]$,
construct $D_S(\mathcal H)$ by placing two copies of
$\mathcal H$ consecutively, preserving their internal colors.
Color each crossing $k$-edge by $c_t$, where $t$ is the
number of its vertices in the first copy. We claim that
\[
 \begin{aligned}
 v_A(D_S(\mathcal H))
 &=2v_A(\mathcal H)
 &&\text{if } S\subseteq A,\\
 v_A(D_S(\mathcal H))
 &\le v_A(\mathcal H)+k-2
 &&\text{if } S\nsubseteq A.
 \end{aligned}
\]

Indeed, each copy contributes at most $v_A(\mathcal H)$
vertices to such a sequence. If $S\subseteq A$, every
crossing edge has its color in $A$, so concatenating a
longest such sequence from each copy gives equality.

If $S\nsubseteq A$, choose $t\in[k-1]$ with $c_t\notin A$.
A sequence containing at least $t$ vertices from the first
copy and at least $k-t$ from the second has a consecutive
$k$-term block of color $c_t$, consisting of the last $t$
selected vertices in the first copy and the first $k-t$
in the second. Thus one copy contributes at most
$\max\{t-1,k-t-1\}\le k-2$ vertices, proving the claim.

Starting with the single-vertex hypergraph $\mathcal H_0$,
we perform $\ell$ rounds, applying $D_S$ once for each
$(k-1)$-subset $S$ of $[q]$ in a fixed order during each
round. The resulting hypergraph $\mathcal H_\ell$ has
$2^{\ell\binom q{k-1}}$ vertices.

Fix $A\in\binom{[q]}p$. In each round, the
$\binom p{k-1}$ operations with $S\subseteq A$ double
$v_A$, while each remaining operation increases it by at
most $k-2$. Since each such increase is doubled at most
$\binom p{k-1}$ times within the same round, we have
\[
 v_A(\mathcal H_\ell)
 \le 2^{\binom p{k-1}}
 \left(v_A(\mathcal H_{\ell-1})
 +(k-2)\left(\binom q{k-1}-\binom p{k-1}\right)\right).
\]
Iterating this inequality and using $v_A(\mathcal H_0)=1$,
we obtain
\[
 \begin{aligned}
 \frac{v_A(\mathcal H_\ell)}{2^{\ell\binom p{k-1}}}
 &\le 1+(k-2)\left(\binom q{k-1}-\binom p{k-1}\right)
 \sum_{i=0}^{\ell-1}2^{-i\binom p{k-1}}\\
 &\le 1+2(k-2)\left(\binom q{k-1}-\binom p{k-1}\right)
 =:K.
 \end{aligned}
\]

For $n\ge K$, choose $\ell\ge0$ such that
\[
 K2^{\ell\binom p{k-1}}
 \le n<K2^{(\ell+1)\binom p{k-1}}.
\]
Since $v_A(\mathcal H_\ell)\le n$ for every $p$-set $A$,
whereas an $n$-edge tight monotone path has $n+k-1$
vertices, $\mathcal H_\ell$ contains no such path using
at most $p$ colors. Consequently,
\[
 N_k(n;q,p)>2^{\ell\binom q{k-1}}
 >\left(\frac{n}{K2^{\binom p{k-1}}}\right)^{
 \binom q{k-1}/\binom p{k-1}},
\]
which proves the lower bound.

If a Steiner system $S(k-1,p,q)$ exists, then
\(
 C(q,p,k-1)={\binom q{k-1}}/{\binom p{k-1}},
\)
so the two bounds match. In particular, $C(q,p,p)=\binom qp$ when $k=p+1$, and hence
$N_{p+1}(n;q,p)=\Theta(n^{\binom qp})$.
\end{proof}

\section{Cartesian trees and periodicity}\label{sec:rigidity}

In the stepping-up construction, overlapping blocks of numerical
entries can give rise to a periodic sequence of Cartesian trees
even when the entries themselves do not repeat. We show that any vertex on
a short cycle uniquely determines the cycle and explain how
its periodic structure yields a strictly monotone subsequence.

For $M\ge1$, order $U_M=\{0,1\}^M$ by
$\sum_{i=1}^M u_i2^{i-1}$. For distinct $u,v\in U_M$, put
\[
 \delta(u,v)=\max\{i\in[M]:u_i\ne v_i\}.
\]
The \emph{$\delta$-sequence} of an increasing tuple
$v_1<\cdots<v_t$ in $U_M$ is
$(\delta(v_1,v_2),\ldots,\delta(v_{t-1},v_t))$.
As in the Erd\H{o}s--Hajnal stepping-up construction~\cite{EHR,GRS},
every nonempty consecutive block of this sequence has a unique
maximum. Indeed, if the maximum is $j$, then all corresponding
vertices agree in the bits above $j$, and their $j$th bits
change exactly once, from $0$ to $1$.

When a vertex tuple shifts, its $\delta$-sequence loses its first
entry and gains a new one at the end. We use Cartesian trees to
record the position of the maximum in each consecutive block.
A finite real sequence is \emph{admissible} if every nonempty
consecutive block has a unique maximum. 

\begin{definition}[Vuillemin~\cite{Vuillemin}]
\label{def:admissible-trees}
The \emph{Cartesian tree} $\CT(x)$ of an admissible sequence
$x=(x_0,\ldots,x_{m-1})$ is defined recursively.
The empty sequence gives the empty tree. For $m\ge1$, its
vertex set is $\{0,\ldots,m-1\}$, with vertex $i$ corresponding
to $x_i$. If the maximum occurs at position $j$, then $j$
is the root, and the left and right subtrees are constructed
recursively from $(x_0,\ldots,x_{j-1})$ and
$(x_{j+1},\ldots,x_{m-1})$, respectively, retaining the
original indices.
\end{definition}

Thus $\CT(x)$ is an ordered binary tree with $m$ nodes.
Let $\Trees_m$ denote the set of all such trees, with
$\Trees_0$ consisting of the empty tree. Then
$|\Trees_m|=\Cat_m=\frac1{m+1}\binom{2m}{m}$, see, e.g., \cite{Sta}. To realize any such tree, assign distinct
values to its nodes so that each parent has a larger value than
its children, then read the values in inorder traversal.

For $T=\CT(x)$ and $0\le a\le b<m$, define
\begin{equation}\label{eq:tree-restriction}
 T|_{[a,b]}=\CT(x_a,\ldots,x_b),
\end{equation}
with positions reindexed from zero.
The shape of $T$ alone determines this restriction for each
interval $[a,b]$. Indeed, let $j$ be the root of $T$. If $j\notin[a,b]$,
the interval lies entirely in one child subtree, and we
continue recursively within that subtree. If $j\in[a,b]$,
then $x_j$ remains the maximum of the restricted sequence,
so the original node $j$ becomes the root, now indexed by $j-a$.
Its left and right subtrees are obtained
by the same procedure on $[a,j-1]$ and $[j+1,b]$, omitting
empty intervals.

We call two admissible sequences of the same length \emph{equivalent}
if they have the same Cartesian tree. By the restriction rule,
equivalent sequences attain their maxima at the same positions
in all corresponding nonempty consecutive blocks. Conversely,
these positions determine the tree by its recursive definition.
For $x=(x_0,\ldots,x_{m-1})$, we write
$\langle x\rangle=\langle x_0,\ldots,x_{m-1}\rangle$ for its
equivalence class and identify this class with $\CT(x)$.

\subsection{Distance vectors of Cartesian trees}\label{subsec:ct}

For $T\in\Trees_m$, define its \emph{distance vector} $D(T)$
as follows. For $0\le i<m$, the coordinate $D(T)_i$ counts
node~$i$ together with all nodes in its right subtree.
The right subtree of~$i$
consists of the nodes $i+1,\ldots,i+D(T)_i-1$, so $i+D(T)_i-1$ is
the largest index in the subtree rooted at~$i$. If $i+D(T)_i<m$,
then node $i+D(T)_i$ is the first ancestor reached by going up from
a left child. Thus, for any realization $T=\CT(x)$,
\begin{equation}\label{eq:distance-code}
 D(T)_i=\min\bigl(\{j\ge1:i+j<m,\ x_{i+j}>x_i\}
                      \cup\{m-i\}\bigr).
\end{equation}
In particular, restricting to an interval gives
\begin{equation}\label{D-subtree}
 D(T|_{[a,b]})_{i-a}
 =\min\{D(T)_i,b+1-i\}
 \qquad(0\le a\le i\le b<m).
\end{equation}
Since every node between $i$ and $i+D(T)_i-1$ lies in the subtree
rooted at~$i$, its own subtree cannot extend past $i+D(T)_i-1$
(see~\cite[Section~10]{Thomas}). Hence
\begin{equation}\label{eq:finite-nesting}
 1\le D(T)_i\le m-i,\qquad
 D(T)_{i+j}\le D(T)_i-j\quad(1\le j<D(T)_i).
\end{equation}

The vector $D(T)$ determines $T$. For $m>0$, the root is the least index
$i$ with $D(T)_i=m-i$, since its subtree reaches the last node
and every node preceding the root lies in its left subtree. By~\eqref{D-subtree}
we can then recover the distance vectors of both subtrees
and continue recursively.

\subsection{The overlap multigraph}\label{subsec:overlap}

Fix $p\ge1$ and $R\ge2p$. Let $\TreeGraph_R$ be the directed
\emph{overlap multigraph} with vertex set $\Trees_R$.
Each tree $T\in\Trees_{R+1}$ defines a directed edge
\[
 T|_{[0,R-1]}\xrightarrow{\ T\ }T|_{[1,R]}.
\]
We identify each edge $E$ with the tree that defines it,
so that $D(E)$ and $E|_I$ denote the distance vector and
the restriction of this tree to an interval $I$, respectively.
In terms of equivalence classes, an admissible sequence
$(x_0,\ldots,x_R)$ gives the edge
\[
 \langle x_0,\ldots,x_{R-1}\rangle
 \xrightarrow{\ \langle x_0,\ldots,x_R\rangle\ }
 \langle x_1,\ldots,x_R\rangle.
\]
By~\eqref{eq:tree-restriction}, both endpoints are independent
of the representative chosen for the edge.
Distinct trees define distinct edges even when their endpoints
agree. A \emph{short cycle} is a directed cycle of length at
most $p$ in $\TreeGraph_R$, including a loop of length one.

A positive integer $d$ is a \emph{period} of a sequence
$(a_i)_{i\in\mathbb Z}$ if $a_{i+d}=a_i$ for every $i\in\mathbb Z$.
A sequence with a period is \emph{periodic}, and its smallest
positive period is its \emph{least period}.

For a nonempty closed walk in $\TreeGraph_R$ with successive
edges $E_1,\ldots,E_L$, extend the edge sequence in both
directions by setting $E_{i+kL}=E_i$ for $1\le i\le L$ and
$k\in\mathbb Z$. Thus $L$ is a period of the edge sequence,
though it need not be the least one. The equivalence classes
repeat, but their numerical representatives need not.

We associate with the walk a sequence $g=(g_i)_{i\in\mathbb Z}$
by setting
\[
 g_i=
 \begin{cases}
 D(E_i)_0,&D(E_i)_0\le R,\\
 \infty,&D(E_i)_0=R+1.
 \end{cases}
\]
Here $\infty$ exceeds every integer. The following proposition
reduces the study of periods of the edge sequence to that of
$g$, which records only the first coordinate of each distance
vector, with $R+1$ replaced by $\infty$.

\begin{proposition}\label{prop:jump-recovery}
For every $i\in\mathbb Z$, we have
\begin{equation}\label{eq:jump-recovery}
 D(E_i)_j=\min\{g_{i+j},R+1-j\}\qquad(0\le j\le R)
\end{equation}
and
\begin{equation}\label{eq:nested}
 g_i<\infty\quad\Longrightarrow\quad
 g_{i+j}\le g_i-j\qquad(1\le j<g_i).
\end{equation}
In particular, $(g_i,\ldots,g_{i+R})$ uniquely determines $E_i$,
and the sequences $(E_i)_{i\in\mathbb Z}$ and $g$ have the
same least period.
\end{proposition}

\begin{proof}
The overlap gives $E_i|_{[1,R]}=E_{i+1}|_{[0,R-1]}$.
Applying~\eqref{D-subtree} to both sides and comparing
coordinate $j-1$ gives
\[
 D(E_i)_j=\min\{D(E_{i+1})_{j-1},R+1-j\}
 \qquad(1\le j\le R).
\]
Iterating this identity $j$ times yields
\[
 D(E_i)_j
 =\min\{D(E_{i+j})_0,R+1-j,\ldots,R\}
 =\min\{D(E_{i+j})_0,R+1-j\}.
\]
Since $R+1-j\le R$ for $j\ge1$, replacing $D(E_{i+j})_0$
by $\infty$ whenever it equals $R+1$ leaves the minimum
unchanged. For $j=0$, \eqref{eq:jump-recovery} holds
by definition.

Now suppose $g_i<\infty$ and $1\le j<g_i$.
Then $D(E_i)_0=g_i\le R$, so~\eqref{eq:finite-nesting}
applied to $D(E_i)$ gives
\[
 D(E_i)_j\le D(E_i)_0-j=g_i-j\le R-j<R+1-j.
\]
By~\eqref{eq:jump-recovery},
$D(E_i)_j=\min\{g_{i+j},R+1-j\}$.
Since this value is strictly less than $R+1-j$, the minimum
must equal $g_{i+j}$. Hence
$g_{i+j}=D(E_i)_j\le g_i-j$, proving~\eqref{eq:nested}.

By~\eqref{eq:jump-recovery}, the block $(g_i,\ldots,g_{i+R})$
determines $D(E_i)$ and hence $E_i$. Thus any period of $g$
is a period of $(E_i)$. Conversely, every period of $(E_i)$
is a period of $g$ by definition. The two sequences therefore
have the same least period.
\end{proof}

For $i\in\mathbb Z$ and $1\le m\le R+1$, write
\begin{equation}\label{eq:local-code}
 D_m(g,i)=\bigl(\min\{g_{i+j},m-j\}\bigr)_{j=0}^{m-1}.
\end{equation}
For $0\le a\le R+1-m$, the restriction of $E_i$ to
$[a,a+m-1]$ has $m$ nodes. By~\eqref{D-subtree} and
\eqref{eq:jump-recovery}, for each $0\le j<m$ we have
\[
 \begin{aligned}
 D(E_i|_{[a,a+m-1]})_j
 &=\min\{D(E_i)_{a+j},m-j\}\\
 &=\min\{g_{i+a+j},R+1-a-j,m-j\}\\
 &=\min\{g_{i+a+j},m-j\},
 \end{aligned}
\]
where the last equality follows from $a+m\le R+1$.
Hence
\begin{equation}\label{eq:restricted-code}
 D(E_i|_{[a,a+m-1]})=D_m(g,i+a).
\end{equation}
In particular, we can read these vectors from the restrictions
of a single edge, without choosing numerical realizations of
the entire walk.

\subsection{Periods of closed walks}\label{subsec:short}

We compare distance vectors of the same length
lexicographically. That is, for distinct vectors $x$ and $y$,
we write $x<y$ if $x_j<y_j$ at the first coordinate $j$
at which they differ.

Let $g$ be the sequence associated with the nonempty closed walk
under consideration. Put
\[
 \mathsf M=(\mathsf M_0,\ldots,\mathsf M_p)
 =\max_{i\in\mathbb Z}D_{p+1}(g,i).
\]
We say that $\mathsf M$ occurs at $i$ if $D_{p+1}(g,i)=\mathsf M$.
Since $g$ is periodic, $\mathsf M$ occurs infinitely often in
both directions. The gap between consecutive occurrences at
$a$ and $b>a$ is $b-a$.

Recall that each edge of $\TreeGraph_R$ is a Cartesian tree
$E\in\Trees_{R+1}$ directed from $E|_{[0,R-1]}$ to
$E|_{[1,R]}$. The following theorem shows that if a closed
walk contains an edge lying on no short cycle, then some
two consecutive occurrences of $\mathsf M$ are more than
$p$ steps apart.

\begin{theorem}\label{thm:rigidity}
If a nonempty closed walk in $\TreeGraph_R$ contains an edge
lying on no short cycle, then there exists $i_0\in\mathbb Z$
such that
\[
 D_{p+1}(g,i_0)=\mathsf M,\qquad
 D_{p+1}(g,i)<\mathsf M\quad(i_0-p\le i<i_0).
\]
\end{theorem}

The key to proving Theorem~\ref{thm:rigidity} is the following
lemma. Although $\mathsf M$ records only the truncated values
of $p+1$ consecutive entries of $g$, it uniquely determines
both the gap between consecutive occurrences of $\mathsf M$
and the corresponding block of $g$, provided that all such
gaps are at most $p$.

\begin{lemma}\label{lem:short-return}
Suppose that every gap between consecutive occurrences of
$\mathsf M$ is at most $p$. If $\mathsf M$ occurs at $a$ and
next occurs $e$ steps later, then the following hold.
\begin{enumerate}
\item[\textup{(i)}] For every $0\le j<e$,
\begin{equation}\label{eq:return-bound}
 g_{a+j}<\infty \quad\Longrightarrow\quad g_{a+j}\le e-j.
\end{equation}
\item[\textup{(ii)}] $e$ is the least integer $d\in[p]$ satisfying
\begin{equation}\label{eq:return-code}
 \mathsf M_{d+j}=\min\{\mathsf M_j,p+1-d-j\}
 \qquad(0\le j\le p-d).
\end{equation}

\item[\textup{(iii)}] The vector $\mathsf M$ uniquely determines
$(g_a,\ldots,g_{a+e-1})$, and $e$ is the least period of $g$.
\end{enumerate}
\end{lemma}

\begin{proof}
(i) Write $C_i=D_{p+1}(g,i)$. We first show that
$g_i=\max_{j\in\mathbb Z}g_j$ whenever $C_i=\mathsf M$.
If $\mathsf M_0\le p$, then $\min\{g_j,p+1\}=(C_j)_0\le\mathsf M_0$
for every $j$. Hence every entry of $g$ is finite and at most
$\mathsf M_0$, with equality whenever $C_i=\mathsf M$.
Suppose instead that $\mathsf M_0=p+1$. Then $g_i\ge p+1$
whenever $C_i=\mathsf M$. If any such $g_i$ is finite,
choose $i$ minimizing $g_i$ among these occurrences.
Let $f$ be the gap to the next occurrence. Since
$1\le f\le p<g_i$, \eqref{eq:nested} gives
\[
 g_{i+f}\le g_i-f<g_i,
\]
contradicting the choice of $i$. Hence $g_i=\infty$
whenever $C_i=\mathsf M$.

In either case, $g_{a+e}$ is a maximum entry of $g$.
If $g_{a+j}>e-j$ for some $0\le j<e$ with $g_{a+j}<\infty$,
then~\eqref{eq:nested} gives
\(
 g_{a+e}\le g_{a+j}-(e-j)<g_{a+j},
\)
contradicting the maximality of $g_{a+e}$.
This proves~\eqref{eq:return-bound}.

\medskip
(ii) For each $i\in\mathbb Z$, let $T_i=E_i|_{[0,p]}$.
By~\eqref{eq:restricted-code}, $D(T_i)=C_i$ and
\[
 T_i|_{[t,p]}=T_{i+t}|_{[0,p-t]}\qquad(1\le t\le p),
\]
since both trees have distance vector $D_{p+1-t}(g,i+t)$.
As $C_a=C_{a+e}=\mathsf M$, we have $T_a=T_{a+e}$.
Write this common tree as $T=\langle x_0,\ldots,x_p\rangle$.

By~\eqref{D-subtree} and~\eqref{eq:finite-nesting}, the $j$th coordinates of
$D(T|_{[0,p-d]})$ and $D(T|_{[d,p]})$ are
$\min\{\mathsf M_j,p+1-d-j\}$ and $\mathsf M_{d+j}$, respectively.
Since the distance vector determines the tree,
\eqref{eq:return-code} holds if and only if
\[
 \langle x_0,\ldots,x_{p-d}\rangle
 =\langle x_d,\ldots,x_p\rangle.
\]
In particular, $d=e$ satisfies~\eqref{eq:return-code}, since
$T|_{[e,p]}=T_{a+e}|_{[0,p-e]}=T|_{[0,p-e]}$.

To prove minimality, fix $0<t<e$ and put $u=e-t$.
Since $a+e$ is the next occurrence of $\mathsf M$ after $a$,
we have $C_{a+t}<\mathsf M$. Let $r$ be the first coordinate
at which these vectors differ.

If $r<u$, then $(C_{a+t})_r<\mathsf M_r\le p+1-r$,
so $(C_{a+t})_r=g_{a+t+r}$. As $t+r<e$, \eqref{eq:return-bound} gives
\[
 (C_{a+t})_r\le e-t-r=u-r<p+1-t-r.
\]
On taking the first $p+1-t$ positions of both trees,
each pair of equal coordinates $j<r$ remains equal, since
\eqref{D-subtree} takes the minimum of both entries with
$p+1-t-j$. At coordinate $r$, the smaller entry is strictly
below $p+1-t-r$, so the strict inequality is preserved. Hence
\[
 D(T|_{[t,p]})=D(T_{a+t}|_{[0,p-t]})<D(T|_{[0,p-t]}).
\]

If $r\ge u$, deleting the first $u$ positions simply deletes
the first $u$ coordinates of each distance vector by~\eqref{D-subtree}.
The first difference is therefore preserved at coordinate $r-u$.
Since $t+u=e$, we obtain
\[
 D(T|_{[0,p-u]})=D(T_{a+t}|_{[u,p]})<D(T|_{[u,p]}).
\]

Suppose that some $0<d<e$ satisfies~\eqref{eq:return-code}.
Taking $t=d$ rules out the first inequality, so the second
holds with $u=e-d$. Now take $t=e-d$ and $u=d$.
The first inequality reverses the one just obtained, while
the second contradicts $T|_{[0,p-d]}=T|_{[d,p]}$.
This proves the minimality of $e$.

\medskip
(iii) By part~\textup{(ii)}, $\mathsf M$ determines $e$.
For $0\le j<e$, part~\textup{(i)} gives
$g_{a+j}\le e-j<p+1-j$ whenever $g_{a+j}$ is finite. Hence
\[
 g_{a+j}=
 \begin{cases}
 \mathsf M_j,&\text{if }\mathsf M_j<p+1-j,\\
 \infty,&\text{otherwise}.
 \end{cases}
\]
Thus every gap has length $e$, and the block of $g$ from each
occurrence of $\mathsf M$ up to but excluding the next is the
same. These blocks partition $g$, so $e$ is a period of $g$.
If $g$ had a smaller positive period $d$, then
$D_{p+1}(g,a+d)=D_{p+1}(g,a)=\mathsf M$, contrary to the
choice of $a+e$ as the next occurrence.
\end{proof}

The minimality in Lemma~\ref{lem:short-return}\textup{(ii)} matters.
For example, take $p=4$ and $R=8$. The two consecutive
$9$-term blocks of $(2,1,4,3,6,5,8,7,10,9)$ give a closed
walk of length two, since its first and last $8$-term blocks
are equivalent. The associated sequence $g$ satisfies
$g_{2i+1}=2$ and $g_{2i+2}=1$ for all $i\in\mathbb Z$.
Here $\mathsf M=(2,1,2,1,1)$. Both $d=2$ and $d=4$ satisfy
\eqref{eq:return-code}, but the gap between consecutive
occurrences of $\mathsf M$ is $2$.

\begin{proof}[Proof of Theorem~\ref{thm:rigidity}]
Suppose every gap between consecutive occurrences of $\mathsf M$
is at most $p$. By Lemma~\ref{lem:short-return}\textup{(iii)}
and Proposition~\ref{prop:jump-recovery}, $g$ and the edge
sequence have a common least period $e\le p$.
In particular, $E_{i+e}=E_i$ for every $i$, so the $e$ edges
$E_i,\ldots,E_{i+e-1}$ form a closed walk.

If $E_i$ is not a loop, following it by a shortest return path
in this walk gives a directed cycle of length at most $e$
containing $E_i$. A loop is itself a short cycle. Thus every
edge lies on a short cycle, contrary to the hypothesis.
Hence some gap exceeds $p$. Taking $i_0$ to be the index
of the occurrence at the end of this gap proves the theorem.
\end{proof}

\subsection{Short cycles}\label{subsec:orbits}

The following corollary shows that each short cycle in
$\TreeGraph_R$ is uniquely determined by its maximum
$\mathsf M$ and can be recognized from any one of its vertices.

\begin{corollary}\label{cor:recognition}
In $\TreeGraph_R$, the following hold.
\begin{enumerate}
\item[\textup{(i)}] On a short cycle of length $e$, the indices
$i\in\mathbb Z$ for which $D_{p+1}(g,i)=\mathsf M$ form a
single residue class modulo $e$.
\item[\textup{(ii)}] Distinct short cycles have different
maxima $\mathsf M$ and are vertex-disjoint.
\end{enumerate}
\end{corollary}

\begin{proof}
\textup{(i)} The edge sequence of a short cycle of length $e$
has least period $e$, since its $e$ initial vertices in one
traversal are distinct. By Proposition~\ref{prop:jump-recovery},
$g$ also has least period $e$. In particular, every gap between
consecutive occurrences of $\mathsf M$ is at most $e\le p$.
Lemma~\ref{lem:short-return}\textup{(iii)} now shows that each
gap equals $e$, as required.

\medskip
\textup{(ii)} Suppose two short cycles have the same maximum
$\mathsf M$. Index the edges of each cycle so that $\mathsf M$
occurs at $0$. By part~\textup{(i)} and
Lemma~\ref{lem:short-return}\textup{(ii)--(iii)}, the cycles
have the same length $e$ and their associated sequences agree
on $0,\ldots,e-1$. By periodicity, they agree at every index.
Equation~\eqref{eq:jump-recovery} then gives identical distance
vectors for corresponding edges, so the cycles coincide.

Now let $P$ be the initial vertex of edge $E_i$ on a short
cycle of length $e$. Since $R\ge2p$, \eqref{eq:restricted-code}
gives
\[
 D(P|_{[j,j+p]})=D_{p+1}(g,i+j)\qquad(0\le j<p).
\]
Since $p\ge e$, the indices $i,\ldots,i+p-1$ include every
residue class modulo $e$. Hence
\[
 \mathsf M=\max_{0\le j<p}D(P|_{[j,j+p]}).
\]
Thus $P$ determines $\mathsf M$ and hence the cycle.
In particular, distinct short cycles are vertex-disjoint.
\end{proof}

The periodicity of the tree sequence has a consequence for
the numerical entries. In every realization, the positions
in the residue class from Corollary~\ref{cor:recognition}\textup{(i)}
select a strictly monotone subsequence.

\begin{lemma}\label{lem:canonical-monotone}
Consider a short cycle of length $e$ in $\TreeGraph_R$.
Fix an integer $a$ and a length $1\le m\le R+1$. Let
$x=(x_a,\ldots,x_{a+m-1})$ be an admissible sequence
satisfying $D(\CT(x))=D_m(g,a)$.
Then for every $i$ with $a\le i<i+e<a+m$ and
$D_{p+1}(g,i)=\mathsf M$, we have
\[
 \begin{cases}
 x_i>x_{i+e},&\text{if }\mathsf M_0=p+1,\\
 x_i<x_{i+e},&\text{if }\mathsf M_0\le p.
 \end{cases}
\]
\end{lemma}

\begin{proof}
By Corollary~\ref{cor:recognition}\textup{(i)}, the next
occurrence of $\mathsf M$ after $i$ is at $i+e$.
We consider the sequence $(x_i,x_{i+1},\ldots,x_{i+e})$.
By~\eqref{eq:restricted-code}, $E_a|_{[0,m-1]}$ has distance
vector $D_m(g,a)=D(\CT(x))$. Since the distance vector
determines the tree, $\CT(x)=E_a|_{[0,m-1]}$.
Restricting further to $[i-a,i-a+e]$ and applying
\eqref{eq:restricted-code} again gives
$D(\CT(x_i,x_{i+1},\ldots,x_{i+e}))=D_{e+1}(g,i)$.

Suppose first that $\mathsf M_0=p+1$.
Since $\mathsf M_0=(D_{p+1}(g,i))_0
=\min\{g_i,p+1\}=p+1$, we have $g_i\ge p+1$.
As $e\le p$, it follows that
$(D_{e+1}(g,i))_0=\min\{g_i,e+1\}=e+1$.
By~\eqref{eq:distance-code}, none of
$x_{i+1},\ldots,x_{i+e}$ is greater than $x_i$.
Since $x$ is admissible, the maximum of
$(x_i,\ldots,x_{i+e})$ is unique.
Thus $x_i>x_{i+e}$.

Suppose now that $\mathsf M_0\le p$.
We shall show $x_i<x_{i+e}$.
By the definition of $\mathsf M$, for every $j$ we have
$\min\{g_j,p+1\}=(D_{p+1}(g,j))_0
\le\mathsf M_0\le p$.
Thus every entry of $g$ is finite.

Let $i\le j<i+e$.
By Lemma~\ref{lem:short-return}\textup{(i)}, we have
$1\le g_j\le e-(j-i)=i+e-j$.
It follows that
$(D_{e+1}(g,i))_{j-i}
=\min\{g_j,i+e+1-j\}=g_j$.
By~\eqref{eq:distance-code}, we have
$x_j<x_{j+g_j}$, where $j<j+g_j\le i+e$.

Thus, for every $i\le j<i+e$, there is an entry
in $(x_{j+1},\ldots,x_{i+e})$ greater than $x_j$.
Hence none of $x_i,\ldots,x_{i+e-1}$ can be the
maximum of $(x_i,\ldots,x_{i+e})$.
Therefore $x_{i+e}$ is the maximum, and so
$x_i<x_{i+e}$.
\end{proof}

For a vertex $P$ on a short cycle $C$ of length $e$,
consider the $p$ distance vectors
\[
 D(P|_{[0,p]}),D(P|_{[1,p+1]}),\ldots,
 D(P|_{[p-1,2p-1]}).
\]
By~\eqref{eq:restricted-code} and
Corollary~\ref{cor:recognition}\textup{(i)},
$\mathsf M$ occurs every $e$ steps. Since $e\le p$,
at least one of these $p$ vectors equals $\mathsf M$.

Let $\alpha$ be the position of its first occurrence,
counting from $1$. Thus $1\le\alpha\le e$.
Moving to the next vertex $P'$ advances the starting position
by one. Hence the corresponding index $\alpha'$ satisfies
\begin{equation}\label{eq:phase}
 \alpha'=
 \begin{cases}
 \alpha-1,&\text{if }\alpha>1,\\
 e,&\text{if }\alpha=1.
 \end{cases}
\end{equation}

Index the edges of $C$ so that $E_0$ starts at $P$, and let
$x=(x_0,\ldots,x_R)$ be any representative of $E_0$.
With this indexing, $\mathsf M$ occurs precisely at positions
congruent to $\alpha-1$ modulo $e$. Applying
Lemma~\ref{lem:canonical-monotone} with $a=0$ and $m=R+1$
gives the strictly monotone subsequence
\[
 x_{\alpha-1},\ x_{\alpha-1+e},\ \ldots,\
 x_{\alpha-1+\ell e},
 \qquad \ell=\lfloor(R-\alpha+1)/e\rfloor.
\]
In particular, if $e=1$, the entire sequence $x$ is strictly
monotone. Figure~\ref{fig:short-cycle} illustrates the
case $e=2$.

\begin{figure}[H]
\centering
\small
\[
\begin{array}{@{}r@{\quad}c@{\;}c@{\;}c@{\;}c@{\;}c@{}}

\text{sequence } x:
& \multicolumn{5}{c}{
(1,\textcolor{red}{4},1,\textcolor{red}{5},
1,\textcolor{red}{6})}
\\[8pt]

\text{$4$-tuples}:
& (1,\textcolor{red}{4},1,\textcolor{red}{5})
& \longrightarrow
& (\textcolor{red}{4},1,\textcolor{red}{5},1)
& \longrightarrow
& (1,\textcolor{red}{5},1,\textcolor{red}{6})
\\[6pt]

\text{vertices}:
& P_1=\langle 1,4,1,5\rangle
&& P_2=\langle 4,1,5,1\rangle
&& P_1=\langle 1,5,1,6\rangle
\\[10pt]

\text{short cycle } C:
& \multicolumn{5}{c}{
P_1
\xrightarrow{\;E_1=\langle 1,4,1,5,1\rangle\;}
P_2
\xrightarrow{\;E_2=\langle 4,1,5,1,6\rangle\;}
P_1
}
\\[8pt]

\text{distance vector } D(P):
& \textcolor{blue}{(1,2,1,1)}
& \longrightarrow
& \textcolor{blue}{(2,1,2,1)}
& \longrightarrow
& \textcolor{blue}{(1,2,1,1)}
\\[6pt]

\text{\(D(P|_{[j,j+2]})\) for \(j=0,1\)}:
& (1,2,1),\,\textcolor{red}{(2,1,1)}
&& \textcolor{red}{(2,1,1)},\,(1,2,1)
&& (1,2,1),\,\textcolor{red}{(2,1,1)}
\\[5pt]

\text{index } \alpha:
& \alpha=2
&& \alpha=1
&& \alpha=2
\end{array}
\]
\caption{A short cycle of length $e=2$ for $p=2$ and $R=4$.
Here $\mathsf M=(2,1,1)$ and $\alpha$ alternates between
$2$ and $1$. After one period of two shifts, we return to
the same vertex
$P_1=\langle 1,4,1,5\rangle=\langle 1,5,1,6\rangle$,
while the selected pair shifts from $(4,5)$ to $(5,6)$,
giving the strictly increasing subsequence $(4,5,6)$
shown in red.}
\label{fig:short-cycle}
\end{figure}

\section{Tower heights and stepping up}\label{sec:lower}

In this section we prove Theorem~\ref{thm:all-lower} and
establish a general stepping-up lemma.

From now on, we number the entries of an admissible sequence
$x=(x_1,\ldots,x_m)$ and the nodes of its Cartesian tree $T$
from $1$. We still index $D(T)$ from $0$, so $D(T)_{i-1}$
corresponds to $x_i$. With this convention, \eqref{eq:restricted-code}
reads $D(E_i|_{[a+1,a+m]})=D_m(g,i+a)$ for $0\le a\le R+1-m$.

\subsection{An exponential lower bound}\label{subsec:first-exp}

We begin with $k=p+2$, the first uniformity at which the
tower height is two.

\begin{proposition}\label{prop:first-exp}
For all integers $p\ge1$ and $n\ge2$,
\begin{equation}\label{eq:first-exp}
N_{p+2}(n;p+1,p)>2^{\lfloor(n-2)/p\rfloor+2}.
\end{equation}
\end{proposition}

\begin{proof}
Let $M=\lfloor(n-2)/p\rfloor+2$.
We color each increasing $(p+2)$-tuple in $U_M$
with color $t\in[p+1]$ if the maximum of its $\delta$-sequence is at position $t$. We shall show that every tight monotone path of length $n$ uses all $p+1$ colors.

Fix $t\in[p+1]$.
Let $(d_1,\ldots,d_\ell)$ be an admissible sequence
with $d_i\in[M]$ for all $i\in[\ell]$.
Suppose that the maximum of any $p+1$ consecutive
terms is not at position $t$.
We shall prove by induction on $M\ge1$ that
$\ell\le1+(M-1)p$.

For $M=1$, we have $d_i=1$ for all $i\in[\ell]$.
Since $(d_1,\ldots,d_\ell)$ is admissible,
we have $\ell\le1$.
Suppose that $M\ge2$ and that the result holds
for $M-1$.
Clearly, we may assume that $\ell\ge p+1$.
Let $d_j$ be the unique maximum of the sequence.
We claim that $j\le p$ or $j>\ell-p$.
Suppose to the contrary that $p<j\le\ell-p$.
Since $1\le t\le p+1$, we have
$1\le j-t+1<j-t+p+1\le\ell$.
Consider the $p+1$ consecutive terms
$(d_{j-t+1},\ldots,d_{j-t+p+1})$.
Their maximum is $d_j$, which is at position $t$, a contradiction.

If $d_j$ is among the first $p$ entries, delete
the first $p$ entries. Otherwise, delete the last
$p$ entries.
Since $d_j$ is the unique maximum and $d_j\le M$,
all the remaining entries belong to $[M-1]$.
Moreover, the remaining sequence is still admissible
and has no $p+1$ consecutive entries with maximum
at position $t$.
By the induction hypothesis, we have
$\ell-p\le1+(M-2)p$.
Thus $\ell\le1+(M-1)p$, as desired.

Now suppose to the contrary that there is a tight
monotone path of length $n$ avoiding color $t$.
Since each edge has $p+2$ vertices, this path has
$n+p+1$ vertices. Let $(d_1,\ldots,d_{n+p})$
be its $\delta$-sequence.
By the definition of the coloring, no $p+1$
consecutive entries of this sequence have their
maximum at position $t$.
Since this sequence is admissible, by the above
claim, we have
\[
n+p\le1+(M-1)p
=1+p\lfloor(n-2)/p\rfloor+p
\le n+p-1,
\]
a contradiction.
Therefore every tight monotone path of length $n$
uses all $p+1$ colors.
Since $|U_M|=2^M$, this proves~\eqref{eq:first-exp}.
\end{proof}

\subsection{Edges outside short cycles}\label{subsec:potentials}

As in Section~\ref{sec:rigidity}, fix $R\ge2p$.
Let $W$ be a finite walk in $\TreeGraph_R$.
A \emph{cycle segment} of $W$ is a maximal sequence of
consecutive edges of $W$ that lie on short cycles.
Since distinct short cycles are vertex-disjoint by
Corollary~\ref{cor:recognition}\textup{(ii)}, all edges
of a cycle segment lie on the same short cycle.
For example, if $W=(E_1,\ldots,E_7)$ and only $E_3$
and $E_7$ lie on no short cycle, then $W$ has two cycle
segments, $(E_1,E_2)$ and $(E_4,E_5,E_6)$.

Recall that each edge $E$ of $\TreeGraph_R$ is identified
with a Cartesian tree in $\Trees_{R+1}$. For $0\le i\le R-p$,
let
\[
 T_i=E|_{[i+1,i+p+1]}
\]
be its restriction to $p+1$ consecutive positions.
Let $\chi_p(E)$ be the smallest index $i$ for which
$D(T_i)$ is lexicographically maximal among
$D(T_0),\ldots,D(T_p)$. Thus
\begin{equation}\label{eq:exception}
 \chi_p(E)=\min\{i\in\{0,\ldots,p\}:
 D(T_i)=\max_{0\le j\le p}D(T_j)\}.
\end{equation}

Suppose that $E$ lies on a short cycle of length $e$
and that its initial vertex has index $\alpha$.
By Corollary~\ref{cor:recognition}\textup{(i)}, the maximum
distance vector $\mathsf M$ of the cycle occurs every $e$
steps. Since $e\le p$, it occurs among
$D(T_0),\ldots,D(T_{p-1})$. By the definition of $\alpha$, the first occurrence of
$\mathsf M$ is at position $\alpha$, corresponding to
$D(T_{\alpha-1})$. Hence $\chi_p(E)=\alpha-1$.

For $1\le e\le p$, let $J_e(R)$ consist of those indices
$j\in\{0,\ldots,e-1\}$ for which $T_{j+e}$ lies beyond
the end of the sequence $T_0,\ldots,T_{R-p}$. Thus
\begin{equation}\label{eq:Je}
 J_e(R)=\{j:0\le j<e,\ j+e>R-p\}.
\end{equation}

The following lemma assigns a potential to each vertex of
$\TreeGraph_R$ so that, along every edge outside the short
cycles, all but at most one coordinate strictly increase.
\begin{lemma}\label{lem:selective}
For integers $p\ge1$ and $R\ge2p$, there exists a map
$\nu_{p,R}\colon\Trees_R\to[\Cat_R]_0^{p+1}$.
For each vertex $v$ of $\TreeGraph_R$, we denote
the $j$th coordinate of the vector $\nu_{p,R}(v)$
by $\nu_{p,R}(v)_j$, where $0\le j\le p$.
For every edge $P\xrightarrow{E}Q$ in $\TreeGraph_R$,
with $P,Q\in\Trees_R$ and $E\in\Trees_{R+1}$,
the following hold.
\begin{enumerate}

\item[\textup{(i)}]
If $E$ lies on a short cycle of length $e$, then
$\nu_{p,R}(P)_j=\nu_{p,R}(Q)_j$ for every $j\notin J_e(R)$
and $\nu_{p,R}(P)_j\le\nu_{p,R}(Q)_j$ for every
$j\in J_e(R)\setminus\{\chi_p(E)\}$.

\item[\textup{(ii)}]
If $E$ lies on no short cycle, then
$\nu_{p,R}(P)_j<\nu_{p,R}(Q)_j$ for every $j\ne\chi_p(E)$.

\end{enumerate}
\end{lemma}

\begin{proof}
Fix $j\in\{0,\ldots,p\}$.
We construct a weighted spanning subgraph $H$ of
$\TreeGraph_R$ as follows. For each short cycle of length
$e$, we include all its edges in $H$ with weight $0$,
except that if $j\in J_e(R)$, we omit the unique edge $E$ with $\chi_p(E)=j$,
whose uniqueness follows from~\eqref{eq:phase}. By Corollary~\ref{cor:recognition}\textup{(ii)},
distinct short cycles are vertex-disjoint.
For each edge $E$ outside the short cycles, we include
$E$ in $H$ with weight $1$ if and only if $\chi_p(E)\ne j$.

We first show that every closed walk in $H$ has total
weight zero. Suppose to the contrary that there is a closed
walk $W$ in $H$ with positive total weight.
Let $(E_i)_{i\in\mathbb Z}$ be the periodically extended
edge sequence of $W$, and let $g$ be its associated sequence.
Put $C_i=D_{p+1}(g,i)$ and $\mathsf M=\max_{i\in\mathbb Z}C_i$.
By~\eqref{eq:restricted-code},
we have $D(E_i|_{[r+1,r+p+1]})=C_{i+r}$ for every
$0\le r\le R-p$. Since $W$ has positive total weight,
it contains an edge outside the short cycles.
By Theorem~\ref{thm:rigidity}, some gap between consecutive
occurrences of $\mathsf M$ exceeds $p$.

Let $a<i<b$ be three consecutive indices at which
$C_a=C_i=C_b=\mathsf M$.
We claim that if $i-a>j$, then $j<b-i\le p$.

Suppose that $i-a>j$.
Then $C_h<\mathsf M$ for every $i-j\le h<i$
and $C_i=\mathsf M$.
Thus $\mathsf M$ first appears in the sequence
$(C_{i-j},\ldots,C_{i-j+p})$ at position $j+1$.
Put $E=E_{i-j}$. By~\eqref{eq:exception}, $\chi_p(E)=j$.
Since $E$ belongs to $H$, the construction of $H$ implies
that $E$ lies on a short cycle of length $e\le p$.
The initial vertex of $E$ therefore has index
$\alpha=\chi_p(E)+1=j+1\le e$.
Moreover, the maximum distance vector of this short cycle
is $D(E|_{[j+1,j+p+1]})=C_i=\mathsf M$.

Since $E$ belongs to $H$ and $\chi_p(E)=j$,
we have $j\notin J_e(R)$.
As $j<e$, it follows from~\eqref{eq:Je} that $j+e\le R-p$.
Hence, for every $0\le r\le e$,
$C_{i+r}=D(E|_{[j+r+1,j+r+p+1]})$.
Since $j+e\le R-p$, all these restrictions lie within $E$.
Hence $C_i,\ldots,C_{i+e}$ depend only on $E$ and are
the same whether we follow $W$ or the short cycle
containing $E$, even if $W$ leaves the cycle immediately
after $E$.
Corollary~\ref{cor:recognition}\textup{(i)} applied to that
cycle therefore gives $C_{i+e}=\mathsf M$ and
$C_{i+r}<\mathsf M$ for every $1\le r<e$.
Hence $b-i=e$, and so $j<b-i\le p$, proving the claim.

Starting with a gap greater than $p\ge j$, the claim
implies that the next gap is greater than $j$ and at
most $p$. Repeated application of the claim gives the
same bounds for every subsequent gap. Since $(C_i)$
is periodic, the original gap must recur, a contradiction.
Thus every closed walk in $H$ has total weight zero.

It follows that every finite walk in $H$ has weight at most
$\Cat_R-1$. Indeed, deleting closed subwalks preserves the
total weight and leaves a simple path with at most
$|\Trees_R|-1=\Cat_R-1$ edges, each of weight at most $1$.

For each vertex $v\in\Trees_R$, let $\nu_{p,R}(v)_j$
be the maximum weight of a finite walk in $H$ ending at $v$.
Since the trivial walk at $v$ has weight zero,
we have $0\le\nu_{p,R}(v)_j\le\Cat_R-1$.
For every edge $P\xrightarrow{E}Q$ of $H$ with weight $w$,
appending $E$ to a walk of maximum weight ending at $P$
gives $\nu_{p,R}(Q)_j\ge\nu_{p,R}(P)_j+w$.
Now consider any edge $P\xrightarrow{E}Q$ of $\TreeGraph_R$.

\medskip
\noindent
\textup{(i)} Suppose that $E$ lies on a short cycle $C$
of length $e$. If $j\notin J_e(R)$, then every edge of
$C$ belongs to $H$ with weight $0$. Hence the $j$th
coordinate is nondecreasing along $C$ and therefore
constant, giving $\nu_{p,R}(P)_j=\nu_{p,R}(Q)_j$.
If $j\in J_e(R)$ and $j\ne\chi_p(E)$, then $E$ belongs
to $H$ with weight $0$, so
$\nu_{p,R}(P)_j\le\nu_{p,R}(Q)_j$.

\medskip
\noindent
\textup{(ii)} Suppose that $E$ lies on no short cycle.
If $j\ne\chi_p(E)$, then $E$ belongs to $H$ with weight
$1$, so $\nu_{p,R}(P)_j<\nu_{p,R}(Q)_j$.
\end{proof}

Suppose a coordinate of $\nu_{p,R}$ is nondecreasing along a
finite walk and increases strictly on every edge outside the
short cycles. Since this coordinate takes values in $[\Cat_R]_0$,
there are at most $\Cat_R-1$ such edges and hence at most
$\Cat_R$ cycle segments.
If $B$ is a positive integer and every cycle segment has fewer than $B$ edges, then the number of edges
in the whole walk is at most
\begin{equation}\label{eq:run-bound}
 (\Cat_R-1)+(B-1)\Cat_R=B\Cat_R-1.
\end{equation}

\subsection{Selecting monotone tuples}\label{subsec:stepping}

The following lemma shows how to select strictly monotone
tuples along a short cycle so that each traversal of the
cycle induces a single shift of the selected tuple.

\begin{lemma}\label{lem:sampling}
Let $d\ge R+1$, $R\ge2p$, and $\ell\ge1$.
Consider consecutive $d$-tuples in an admissible sequence.
Suppose that the Cartesian trees of all consecutive
$(R+1)$-term blocks in these tuples lie on a common short
cycle of length $e$ in $\TreeGraph_R$.

For each $d$-tuple $x=(x_1,\ldots,x_d)$, let $\alpha$ be the
index of the initial vertex of $\langle x_1,\ldots,x_{R+1}\rangle$.
Whenever $\alpha+e\ell\le d$, select the $(\ell+1)$-tuple
\begin{equation}\label{eq:sample-rule}
 (x_\alpha,x_{\alpha+e},\ldots,x_{\alpha+e\ell}).
\end{equation}
Then the following hold.

\begin{enumerate}
\item[\textup{(i)}] 
Each selected tuple is strictly monotone in a direction
determined by the cycle.

\item[\textup{(ii)}] 
When $\alpha$ decreases by one, the selected tuple,
if defined, remains defined and unchanged.

\item[\textup{(iii)}] 
When $\alpha$ returns to its original value after one
traversal of the cycle, the selected tuple, if defined,
undergoes a single shift.
\end{enumerate}

\end{lemma}

\begin{proof}
\textup{(i)} Fix a $d$-tuple $x=(x_1,\ldots,x_d)$ for which
\eqref{eq:sample-rule} is defined. It suffices to show that
all consecutive pairs of selected entries have the same
strict ordering.

Index the periodically extended edge sequence
$(E_a)_{a\in\mathbb Z}$ of the cycle so that
$E_1=\langle x_1,\ldots,x_{R+1}\rangle$.
Since consecutive $(R+1)$-term blocks overlap in $R$ entries
and their Cartesian trees lie on the same directed cycle,
these trees follow the cycle in order. Hence
$E_a=\langle x_a,\ldots,x_{a+R}\rangle$ for $1\le a\le d-R$.
Let $g$ be the corresponding sequence.
By the definition of $\alpha$ and~\eqref{eq:restricted-code},
we have $D_{p+1}(g,\alpha)=\mathsf M$.
Corollary~\ref{cor:recognition}\textup{(i)} therefore gives
\[
 D_{p+1}(g,i)=\mathsf M
 \quad\Longleftrightarrow\quad i\equiv\alpha\pmod e.
\]

Consider two consecutive selected entries $x_i,x_{i+e}$,
where $i=\alpha+re$ for some $0\le r<\ell$.
Since $e\le R$ and $d\ge R+1$, both entries lie in some
consecutive block $(x_a,\ldots,x_{a+R})$ of $x$.
By~\eqref{eq:restricted-code}, this block has distance
vector $D(E_a)=D_{R+1}(g,a)$.
Since $D_{p+1}(g,i)=\mathsf M$,
Lemma~\ref{lem:canonical-monotone} gives
$x_i>x_{i+e}$ if $\mathsf M_0=p+1$ and
$x_i<x_{i+e}$ otherwise. Thus every consecutive pair
has the same strict ordering.

\medskip
\noindent
\textup{(ii)} Suppose that the $d$-tuple shifts one place
to the right and the index decreases from $\alpha$ to
$\alpha-1$. Since $(\alpha-1)+e\ell<\alpha+e\ell\le d$,
the selected tuple remains defined. Each selected position
within the new $d$-tuple decreases by one, exactly
compensating for the shift of the $d$-tuple. Hence the
selected entries remain unchanged.

\medskip
\noindent
\textup{(iii)} By~\eqref{eq:phase}, the next occurrence
of the same index $\alpha$ is exactly $e$ steps later.
Thus each selected position in the original sequence
increases by $e$. Since consecutive selected positions
are $e$ apart, the last $\ell$ entries of the earlier
tuple are the first $\ell$ entries of the later tuple.
Hence the selected tuple undergoes a single shift.
\end{proof}

When a selected tuple in $[M]$ is decreasing, we replace each
entry $x$ by $M+1-x$ before assigning a color or a set of colors
to the tuple.
This preserves shifts since the direction is fixed throughout
the cycle segment.

We now prove the stepping-up bound for $p+1$ colors.
In this step, $s$ denotes the starting tower height, so the
height at uniformity $ps+2$ is $s+1$. For $2\le e\le p$, let
\begin{equation}\label{eq:residue-groups}
 t_j=t_j(e)=\left\lfloor\frac{p-j}{e}\right\rfloor
 \quad(0\le j<e),\qquad
 \sum_{j=0}^{e-1}(t_j+1)=p+1.
\end{equation}
Indeed, $t_j+1$ counts the members of $\{0,\ldots,p\}$ congruent
to $j$ modulo $e$.

\begin{theorem}\label{thm:minimum-step}
Let $p\ge1$, $s\ge2$, and $n\ge1$ be integers. Put $L=p(s-2)$ and
let $M$ be the largest integer satisfying
\begin{equation}\label{eq:minimum-terms}
 \begin{aligned}
 M&<N_{ps+1}(n;p+1,p),\\
 M&<N_{(s-1)t+2}(n;t+1,t)
 \qquad(1\le t\le\lfloor p/2\rfloor),
 \end{aligned}
\end{equation}
where the second condition is vacuous when $p=1$. Then
\begin{equation}\label{eq:minimum-step}
 N_{ps+2}\bigl((pn+L)\Cat_{2p};p+1,p\bigr)>2^M.
\end{equation}
\end{theorem}

\begin{proof}
Use colors $0,\ldots,p$. By~\eqref{eq:minimum-terms}, we have
$M\le N_{ps+1}(n;p+1,p)-1$, so we may fix a $(p+1)$-coloring of
$\binom{[M]}{ps+1}$ with no $n$-edge path using at most $p$ colors.
Likewise, for each $1\le t\le\lfloor p/2\rfloor$, we may fix a
$(t+1)$-coloring of $\binom{[M]}{(s-1)t+2}$ with no $n$-edge path
using at most $t$ colors. For each $e\in\{2,\ldots,p\}$ and
$0\le j<e$, let $A_j=\{j,j+e,\ldots,j+t_je\}\subseteq\{0,\ldots,p\}$
be the residue class of $j$ modulo~$e$. These sets partition
$\{0,\ldots,p\}$, have sizes $|A_j|=t_j+1$, and satisfy
$A_j=\{j\}$ whenever $t_j=0$.

\smallskip\noindent
\emph{The coloring.}
Given an increasing $(ps+2)$-tuple in $U_M$, let $x=(x_1,\ldots,x_{ps+1})$
be its $\delta$-sequence and put
\[
 E_i=\langle x_{i+1},\ldots,x_{i+2p+1}\rangle\qquad(0\le i\le L).
\]
If $E_0$ lies outside the short cycles of $\TreeGraph_{2p}$, assign
color $\chi_p(E_0)$ to the original $(ps+2)$-tuple. Otherwise let
$e\le p$ be the length of its short cycle, $\alpha$ the index of
its initial vertex, and $j=\alpha-1$. If some $E_i$ ($1\le i\le L$)
lies off this cycle, assign color~$j$ to the tuple.

It remains to color a tuple whose trees $E_0,\ldots,E_L$ all lie
on this cycle. For $e=1$, Lemma~\ref{lem:sampling}\textup{(i)} shows that $x$
is strictly monotone; apply the auxiliary coloring of
$\binom{[M]}{ps+1}$ to $x$ (reflecting decreasing tuples).
Now suppose $e\ge2$. If $t_j=0$, assign color~$j$ to the original tuple.
If $t_j>0$, apply the auxiliary coloring for $t_j$, with color
set $A_j$, to the tuple
\begin{equation}\label{eq:basic-sample}
 (x_{j+1},x_{j+1+e},\ldots,x_{j+1+e((s-1)t_j+1)}).
\end{equation}
This tuple has $(s-1)t_j+2$ entries, and since $et_j\le p-j$,
$s\ge2$, and $e\le p$, its last index satisfies
\[
 j+1+e((s-1)t_j+1)
 \le (s-1)p+e+1-(s-2)j\le ps+1.
\]
Lemma~\ref{lem:sampling}\textup{(i)} ensures that~\eqref{eq:basic-sample} is
strictly monotone. Figure~\ref{fig:cycle-shift} illustrates the
shift between two consecutive visits to the same index.

\begin{figure}[!t]
\centering
\small
\[
\begin{array}{c|cccc}
\text{step} & 1&2&3&4\\ \hline
\alpha &1&2&1&2\\
A_{\alpha-1}&\{0,2\}&\{1,3\}&\{0,2\}&\{1,3\}\\[2pt]
\text{selected entries}
 &\textcolor{blue!65!black}{(x_1,x_3,x_5,x_7)}
 &(x_3,x_5,x_7,x_9)
 &\textcolor{blue!65!black}{(x_3,x_5,x_7,x_9)}
 &(x_5,x_7,x_9,x_{11})
\end{array}
\]
\caption{The choice in~\eqref{eq:basic-sample} for $p=s=3$ and
$e=2$ (where $t_0=t_1=1$). Subscripts refer to the entire $\delta$-sequence
of the path. At the two visits to $\alpha=1$ the highlighted tuples
differ by one shift.}\label{fig:cycle-shift}
\end{figure}

\smallskip\noindent
\emph{Bounding a path.}
Consider a tight monotone path in $U_M$ using at most $p$ colors.
It omits some color $b\in\{0,\ldots,p\}$. The trees $E_0$
of its consecutive edges trace a walk in $\TreeGraph_{2p}$.
By Lemma~\ref{lem:selective}\textup{(ii)}, coordinate~$b$ of
$\nu_{p,2p}$ increases strictly on every edge outside the short
cycles (as no such edge can receive color $\chi_p(E_0)=b$).
By Lemma~\ref{lem:selective}\textup{(i)}, coordinate~$b$ can
decrease on an $e$-cycle only when $b=\alpha-1=j$ and $j+e>p$.
Since $0\le j=\alpha-1<e$, the case $e=1$ would give
$j+e=1\le p$. Thus $e\ge2$, and $0\le p-j<e$ gives
$t_j=\lfloor(p-j)/e\rfloor=0$. In this case our coloring assigns
color $j=b$ whether or not all $E_i$ stay on the cycle, contrary
to the choice of $b$. Hence coordinate~$b$ of $\nu_{p,2p}$ never
decreases along the walk.

Suppose a cycle segment on a short cycle of length $e$ had at least
$pn+L$ edges. For each of its first $pn$ edges, every tree $E_i$
($0\le i\le L$) coincides with the tree $E_0$ of the edge $i$
steps later in the cycle segment, and therefore lies on the same
$e$-cycle.
If $e=1$, take the $(ps+1)$-tuples obtained from the first $n$
edges, reflecting them if necessary. By Lemma~\ref{lem:sampling}\textup{(iii)},
each tuple after the first is a shift of its predecessor. The $n$
tuples are therefore the $n$ edges of a tight monotone path in
the first auxiliary coloring, forcing more than $p$ colors.
If $e\ge2$, then $pn\ge en$, so each index $\alpha=j+1$ is visited
at least $n$ times among the first $pn$ edges. For $t_j>0$,
the tuples~\eqref{eq:basic-sample} at the first $n$ visits to
this index form an $n$-edge path by Lemma~\ref{lem:sampling}\textup{(iii)}.
Hence at least $t_j+1$ colors in $A_j$ occur. For $t_j=0$ the
unique color $j\in A_j$ occurs at every visit. Since the sets
$A_0,\ldots,A_{e-1}$ are disjoint,~\eqref{eq:residue-groups} gives
at least $\sum_{j=0}^{e-1}(t_j+1)=p+1$ colors, a contradiction.
Thus every cycle segment has fewer than $pn+L$ edges, and~\eqref{eq:run-bound}
with $B=pn+L$ and $R=2p$ yields~\eqref{eq:minimum-step}.
\end{proof}

\subsection{Proof of Theorem~\ref{thm:all-lower}}\label{subsec:completion}

For $s\ge2$, let $M$ be as in~\eqref{eq:minimum-terms}.
Since $pn+p(s-2)\le p(s-1)n$ for $n\ge1$,
Theorem~\ref{thm:minimum-step} and monotonicity in $n$ give
\begin{equation}\label{eq:quantitative-step}
 N_{ps+2}(B_{p,s}n;p+1,p)>2^M,\qquad
 B_{p,s}=p(s-1)\Cat_{2p}.
\end{equation}
For every $s\ge1$ we have
\begin{equation}\label{eq:tower-minus-one}
 \twr_s(x)-1\ge \twr_s(x/2)\qquad(x\ge2).
\end{equation}
For $s=1$ this is $x-1\ge x/2$. If it holds at height $s$, then
$\twr_{s+1}(x)\ge2\twr_{s+1}(x/2)$, which suffices for the next step.

We now iterate~\eqref{eq:quantitative-step} to obtain an
explicit form of Theorem~\ref{thm:all-lower}.

\begin{proposition}\label{prop:explicit}
Let $p\ge1$, $k\ge2$, and $Q_{p,k}=4pk\Cat_{2p}$.
For every integer $n\ge Q_{p,k}^{2k}$,
\[
 N_k(n;p+1,p)\ge
 \twr_{\lceil(k-1)/p\rceil}\!\left(\frac{n}{Q_{p,k}^k}\right).
\]
\end{proposition}

\begin{proof}
We proceed by strong induction on $k\ge2$ for all $p\ge1$
simultaneously. Put $Q=Q_{p,k}$. If $k\le p+1$, then
$\lceil(k-1)/p\rceil=1$ and $N_k(n;p+1,p)\ge n+k-1>n/Q^k$.
If $p+2\le k\le2p+1$, then $\lceil(k-1)/p\rceil=2$ and
$n\ge Q^{2k}\ge2$. Write $n-2=ap+b$ with $0\le b<p$.
Since $b+2\le p+1\le 2p$, we have
$\lfloor(n-2)/p\rfloor+2=a+2\ge a+(b+2)/p=n/p$.
By monotonicity in $k$, Proposition~\ref{prop:first-exp}, and $Q^k\ge p$,
\[
 N_k(n;p+1,p)\ge N_{p+2}(n;p+1,p)>2^{a+2}
 \ge 2^{n/p}\ge \twr_2(n/Q^k).
\]

Suppose now that $k>2p+1$. If $k\not\equiv2\pmod p$, then $k-1$
and $k$ have the same tower height $\lceil(k-1)/p\rceil$. Since
$Q_{p,k-1}\le Q$, we have $n\ge Q^{2k}\ge Q_{p,k-1}^{2(k-1)}$ and
$Q_{p,k-1}^{k-1}\le Q^k$, so the induction hypothesis at $k-1$ and
monotonicity in~$k$ give the result.

It remains to treat $k=p(s-1)+2$, where $s=\lceil(k-1)/p\rceil\ge3$.
To step up from height $s-1$ to height $s$, set $B=B_{p,s-1}$
and $m=\lfloor n/B\rfloor$. Since $s-2<k$, we have $4B\le Q$.
Together with $n\ge Q^{2k}$, this gives $n/B\ge 4Q^{2k-1}\ge4$.
For any real number $x\ge4$ we have $\lfloor x\rfloor>x-1\ge x/2$,
and therefore
\[
 m\ge\frac{n}{2B}\ge 2Q^{2k-1}\ge Q^{2k-2}.
\]
With $s-1$ and $m$ in place of $s$ and $n$ in~\eqref{eq:minimum-terms},
$M$ is the minimum of $N_j(m;t+1,t)-1$ over the pairs $(t,j)$ satisfying
\[
 (t,j)=(p,p(s-1)+1)\quad\text{or}\quad
 1\le t\le\lfloor p/2\rfloor,\quad j=(s-2)t+2.
\]
In either case $j\le k-1$, $t\le p$, $Q_{t,j}\le Q$, and
$\lceil(j-1)/t\rceil=s-1$. Thus $m\ge Q^{2k-2}\ge Q_{t,j}^{2j}$, so
the induction hypothesis applies to each such pair.
Since $Q_{t,j}^j\le Q^{k-1}$ and $m/Q^{k-1}\ge 2Q^k\ge2$,
we obtain
\[
 N_j(m;t+1,t)-1\ge \twr_{s-1}\bigl(m/Q_{t,j}^j\bigr)-1
 \ge \twr_{s-1}\bigl(m/Q^{k-1}\bigr)-1
 \ge \twr_{s-1}\bigl(m/(2Q^{k-1})\bigr)
\]
by~\eqref{eq:tower-minus-one}. Taking the minimum gives
$M\ge \twr_{s-1}(m/(2Q^{k-1}))$. Using~\eqref{eq:quantitative-step},
$Bm\le n$, $m\ge n/(2B)$, and $4B\le Q$, we conclude that
\begin{align*}
 N_k(n;p+1,p)
 &\ge N_k(Bm;p+1,p)>2^M
 \ge \twr_s\!\left(\frac{m}{2Q^{k-1}}\right)\\
 &\ge \twr_s\!\left(\frac{n}{4BQ^{k-1}}\right)
 \ge \twr_s\!\left(\frac{n}{Q^k}\right).\qedhere
\end{align*}
\end{proof}

Taking $c=Q_{p,k}^{-k}$ in Proposition~\ref{prop:explicit} proves
Theorem~\ref{thm:all-lower}.

\subsection{A general stepping-up lemma}\label{subsec:common-step}

The preceding stepping-up argument determines the tower
height of $N_k(n;q,p)$. To obtain the sharp exponents in
Theorem~\ref{thm:matching}, we develop a more general
stepping-up lemma in which we assign a set of colors to each edge.
The set of colors used by a path is the union of the sets
assigned to its edges.

By Lemma~\ref{lem:sampling}\textup{(ii)}, consecutive edges of a
tight monotone path can give the same selected tuple when the
corresponding edges of the overlap multigraph lie on the same short cycle.
We can use this tuple to assign different sets of colors to
these consecutive edges.

Fix integers $h\ge2$, $b\ge\tau\ge1$, $q\ge hb+\tau$, $s\ge3$,
and $1\le\rho\le h$, and put $d=h(s-1)+\rho$.
Each edge in the construction has $d+1$ vertices, so its
$\delta$-sequence has length $d$.
In a set $\mathcal C$ of $q$ colors, choose pairwise disjoint sets
$C_0,\ldots,C_h$ and subsets $B_i\subseteq C_i$ with
\[
 |B_0|=\cdots=|B_{h-1}|=b,\qquad |B_h|=\tau.
\]
For each possible cycle length $1\le e\le h$, write
\begin{equation}\label{eq:cycle-parameters}
 h=te+u,\quad 0\le u<e,\qquad
 \kappa=(s-2)u+\rho,\qquad\text{so that}\qquad d=et(s-1)+u+\kappa.
\end{equation}
For $\kappa\le e$ and integers $v$ and $L$ satisfying
\begin{equation}\label{eq:cycle-choice}
 u+\rho\le v\le\min\{e,u+\kappa\},\qquad L=t(s-1)+1,
\end{equation}
define
\begin{equation}\label{eq:cycle-palette}
 \mathcal C_e=\mathcal C\setminus
 \bigcup_{j=v}^{e-1}\bigcup_{a=0}^{t-1}B_{j+ae},
 \qquad |\mathcal C_e|=q-(e-v)tb.
\end{equation}
Here the indices $j+ae$ are distinct and satisfy
$j+ae\le te-1<h$, so the $(e-v)t$ sets removed from
$\mathcal C$ are pairwise disjoint and each has size $b$.

The next lemma reduces the construction at height $s$ to
assigning sets of colors to tuples at height $s-1$.
For each $e\in[h]$ with $\kappa\le e$, we use the same family
of maps for all short cycles of length $e$.

\begin{lemma}\label{lem:common-step}
With the above notation, let $\gamma>0$.
For each $e\in[h]$ with $1\le\kappa\le e$, fix an integer
$v$ satisfying~\eqref{eq:cycle-choice} and a constant $c_e>0$.
For each $1\le\alpha\le v$, choose $L_\alpha\in\{L,L+1\}$,
allowing $L_\alpha=L+1$ only if $\alpha+e\le u+\kappa$.

Suppose that for each such $e$ and every sufficiently large $m$,
there exist an integer $M_e\ge\twr_{s-1}(c_e m^\gamma)$ and maps
$\phi_{e,\alpha}\colon\binom{[M_e]}{L_\alpha}
\to\binom{\mathcal C_e}{b}$ $(1\le\alpha\le v)$
with the following properties.
\begin{enumerate}
\item[\textup{(i)}]
For every increasing sequence $y_1<\cdots<y_{m+L-1}$ in $[M_e]$,
\[
 \left|\bigcup_{\alpha=1}^{v}\bigcup_{j=1}^{m+L-L_\alpha}
 \phi_{e,\alpha}(\{y_j,\ldots,y_{j+L_\alpha-1}\})\right|
 \ge (tv+u)b+\tau.
\]

\item[\textup{(ii)}]
If $t=1$ and $\kappa<\alpha\le v$, then
$\phi_{e,\alpha}(X)\subseteq C_{\alpha-1}$ for every
$X\in\binom{[M_e]}{L_\alpha}$.
\end{enumerate}

Then there exists a constant $c>0$ such that for all sufficiently
large $n$, there exist an integer $N\ge\twr_s(cn^\gamma)$ and a map
$\Phi\colon\binom{[N]}{d+1}\to\binom{\mathcal C}{b}$
such that for every increasing sequence
$v_1<\cdots<v_{n+d}$ in $[N]$,
\[
 \left|\bigcup_{j=1}^{n}\Phi(\{v_j,\ldots,v_{j+d}\})\right|
 \ge hb+\tau.
\]
\end{lemma}

\begin{proof}
Put $R=d-1\ge2h$ and apply Sections~\ref{sec:rigidity},
\ref{subsec:potentials}, and~\ref{subsec:stepping} with $h$ in place of $p$.
Let $c'$ be the minimum of the constants $c_e$ over all $e\in[h]$
with $\kappa\le e$. This set of indices contains $h$, since $e=h$
gives $\kappa=\rho\le h$.

\smallskip\noindent
\emph{Auxiliary colorings.}
For each $e\in[h]$, group $B_0,\ldots,B_h$ according to their
subscripts modulo $e$. For $0\le j<e$, put $t_j=\lfloor(h-j)/e\rfloor$
and $\mathcal B_j=\{B_{j+ae}:0\le a\le t_j\}$.
Since $h=te+u$, we have $t_j=t$ for $j\le u$ and $t_j=t-1$ for $j>u$.

For each pair $(e,j)$ with $t_j>0$, put $k_j=(s-1)t_j+2$.
Then $\lceil(k_j-1)/t_j\rceil=s$.
Since there are only finitely many such pairs,
Theorem~\ref{thm:all-lower} gives a constant $c_*>0$ such that
$N_{k_j}(m;t_j+1,t_j)\ge\twr_s(c_*m)$ for every such pair
and all sufficiently large $m$.

For a sufficiently large integer $n$, put
$m=\lfloor n/(2h\Cat_R)\rfloor$, $M=\lceil\twr_{s-1}(c'm^\gamma)\rceil$,
and $N=2^M$. Since $2^{c_*m}/m^\gamma\to\infty$ as $n\to\infty$, we have
$\twr_s(c_*m)=\twr_{s-1}(2^{c_*m})>M$.
Thus for each pair $(e,j)$ with $t_j>0$, we can choose a coloring
$g_{e,j}\colon\binom{[M]}{k_j}\to\mathcal B_j$
in which every $m$-edge tight monotone path receives every set in $\mathcal B_j$.

For each $e\in[h]$ with $\kappa\le e$, fix the maps
$\phi_{e,1},\ldots,\phi_{e,v}$ in the hypothesis.
Since $c'\le c_e$ and $M_e$ is an integer, we have $M\le M_e$.
Thus we may apply each $\phi_{e,\alpha}$ to any $L_\alpha$-subset of $[M]$.

\smallskip\noindent
\emph{Construction of $\Phi$.}
Identify $[N]$ with $U_M$ in order. For each edge
$F\in\binom{U_M}{d+1}$, let $x=(x_1,\ldots,x_d)$ be its
$\delta$-sequence and $E=\langle x\rangle$ the corresponding edge
of $\TreeGraph_R$. Whenever the rule below prescribes $B_i$, take
$\Phi(F)$ to be any $b$-subset of $\mathcal C$ containing $B_i$.
Thus $\Phi(F)=B_i$ unless $i=h$ and $\tau<b$.

If $E$ lies on no short cycle, prescribe $B_{\chi_h(E)}$.
Otherwise, $E$ lies on a unique short cycle by
Corollary~\ref{cor:recognition}\textup{(ii)}. Let $e$ be its length
and $\alpha$ the index of the initial vertex of $E$.
For any integer $a\ge2$ with $\alpha+(a-1)e\le d$, select
$x_\alpha,x_{\alpha+e},\ldots,x_{\alpha+(a-1)e}$.
By Lemma~\ref{lem:sampling}\textup{(i)}, these entries are strictly
monotone in a direction determined by the cycle. If they are
decreasing, replace each entry $z$ by $M+1-z$. Denote the resulting
$a$-element set by $X_a(F)$.

\smallskip\noindent
\emph{Case 1. $\kappa\le e$ and $\alpha\le v$.}
Set $\Phi(F)=\phi_{e,\alpha}(X_{L_\alpha}(F))$.
Indeed, $\alpha+(L-1)e\le v+et(s-1)\le d$ by~\eqref{eq:cycle-choice}.
If $L_\alpha=L+1$, then $\alpha+e\le u+\kappa$, so
$\alpha+Le\le et(s-1)+u+\kappa=d$.

\smallskip\noindent
\emph{Case 2. $\kappa>e$, or $\kappa\le e$ and $\alpha>v$.}
Put $j=\alpha-1$. If $t_j=0$, prescribe $B_j$.
Otherwise, prescribe $g_{e,j}(X_{k_j}(F))$.
To verify that $\alpha+(k_j-1)e\le d$ when $t_j>0$, first suppose
$j\le u$. Then $t_j=t$ and $\kappa>e$, since otherwise $j\ge v>u$.
Thus $\alpha+(k_j-1)e\le u+1+e((s-1)t+1)\le d$.
If $j>u$ and $t_j>0$, then $t_j=t-1$, so
$\alpha+(k_j-1)e\le e+e((s-1)(t-1)+1)=et(s-1)-(s-3)e\le d$.

\smallskip\noindent
\emph{Colors used in $m$ full circuits.}
The edges $E$ corresponding to successive edges $F$ of a tight
monotone path form a walk in $\TreeGraph_R$. On a short cycle of length
$e$, the indices repeat in the order $e,e-1,\ldots,1$ by~\eqref{eq:phase}.
We call $e$ consecutive steps with these indices in this order a
\emph{full circuit}. We show that the path edges corresponding to $m$
consecutive full circuits use at least $hb+\tau$ colors.

At any index $\alpha$ in Case~2, put $j=\alpha-1$.
If $t_j>0$, the $m$ tuples selected at this index form an $m$-edge
tight monotone path by Lemma~\ref{lem:sampling}\textup{(iii)}.
Hence $g_{e,j}$ prescribes every set in $\mathcal B_j$.
If $t_j=0$, the only set in $\mathcal B_j$ is $B_j$, which is
prescribed at every visit. Thus if $\kappa>e$, all colors in
$B_0,\ldots,B_h$ occur, giving at least $hb+\tau$ colors.

Now suppose $\kappa\le e$. For $v\le j<e$, we have $j>u$ and
$t_j=t-1$. By~\eqref{eq:cycle-palette}, the groups $\mathcal B_j$
used at indices $j+1>v$ account for all $(e-v)tb$ colors outside
$\mathcal C_e$.

It remains to count the colors at indices $v,\ldots,1$.
Write $F_{r,\alpha}$ for the edge of the path at index $\alpha$
in circuit $r$. Within each circuit the first $L$ selected entries
are the same at these $v$ indices by Lemma~\ref{lem:sampling}\textup{(ii)}.
By part~\textup{(iii)}, they shift by one entry from one circuit to
the next. Thus there are $y_1<\cdots<y_{m+L-1}$ in $[M]$ such that
$X_L(F_{r,\alpha})=\{y_r,\ldots,y_{r+L-1}\}$ for $1\le r\le m$ and
$1\le\alpha\le v$. If $L_\alpha=L+1$ and $r<m$, then by
Lemma~\ref{lem:sampling}\textup{(iii)} with $\ell=L$, the last $L$
entries selected at $F_{r,\alpha}$ are the first $L$ entries
selected at $F_{r+1,\alpha}$.
Hence $X_{L+1}(F_{r,\alpha})=\{y_r,\ldots,y_{r+L}\}$.

By Case~1, for each $1\le\alpha\le v$ and $1\le r\le m+L-L_\alpha$,
we have $\Phi(F_{r,\alpha})=\phi_{e,\alpha}(\{y_r,\ldots,y_{r+L_\alpha-1}\})$.
Thus we use all $m$ circuits when $L_\alpha=L$ and only the first
$m-1$ when $L_\alpha=L+1$. By condition~\textup{(i)}, these $v$ indices
together supply at least $(tv+u)b+\tau$ colors in $\mathcal C_e$.
Adding the colors outside $\mathcal C_e$ gives at least
$(e-v)tb+(tv+u)b+\tau=hb+\tau$ colors.

\smallskip\noindent
\emph{Bounding the length of a path.}
Consider a tight monotone path on $[N]$ and let $S$ be the union
of the sets $\Phi(F)$ over all edges $F$ of the path.
Suppose that $|S|<hb+\tau$. Since the $C_i$ are pairwise disjoint,
$\sum_{i=0}^h|S\cap C_i|\le |S|<\sum_{i=0}^h|B_i|$.
Fix $i$ with $|S\cap C_i|<|B_i|$. Then $B_i\nsubseteq \Phi(F)$
for every edge $F$ of the path. Hence $\chi_h(E)\ne i$ on every edge $E$
of the corresponding walk outside the short cycles. By
Lemma~\ref{lem:selective}\textup{(ii)}, coordinate $i$ of
$\nu_{h,R}$ increases strictly on each such edge.

Suppose that for some edge $F$ of the path this coordinate
decreases along the corresponding edge $E$.
Then $E$ lies on a short cycle of length $e$.
Let $\alpha$ be the index of the initial vertex of $E$.
By Lemma~\ref{lem:selective}\textup{(i)}, we have $i\in J_e(R)$
and $i=\chi_h(E)$. As observed after~\eqref{eq:exception},
$\chi_h(E)=\alpha-1$, so $\alpha=i+1$.
By~\eqref{eq:Je} with $h$ in place of $p$, we have $i<e$ and
$i+e>R-h=h(s-2)+\rho-1\ge h$. Hence $2e>h$, so $t=1$ and $h=e+u$.
Substituting gives $i\ge(s-3)e+\kappa\ge\kappa$. In particular,
$\kappa<e$.

If $\alpha>v$, then $i\ge v>u$, so $t_i=t-1=0$.
Case~2 gives $\Phi(F)=B_i$ since $i<e\le h$, a contradiction.
If $\alpha\le v$, then $\kappa<\alpha=i+1\le v$.
By Case~1 and condition~\textup{(ii)}, we have
$\Phi(F)=\phi_{e,\alpha}(X_{L_\alpha}(F))\subseteq C_{\alpha-1}=C_i$.
Thus $|S\cap C_i|\ge |\Phi(F)|=b=|B_i|$, again a contradiction.

Consequently, coordinate $i$ never decreases along the walk.
Each cycle segment lies on a single short cycle by
Corollary~\ref{cor:recognition}\textup{(ii)}. Any $e(m+1)$
consecutive steps on an $e$-cycle contain $m$ full circuits,
since at most $e-1$ steps precede the first visit to index $e$.
Such a segment would give $|S|\ge hb+\tau$. Hence each cycle
segment has fewer than $h(m+1)$ edges. By~\eqref{eq:run-bound}
with $B=h(m+1)$, the walk, and hence the path, has at most
$h(m+1)\Cat_R-1<n$ edges.

Thus every $n$-edge tight monotone path uses at least $hb+\tau$ colors.
Finally, $m\ge n/(4h\Cat_R)$ for large $n$, so
$N=2^M\ge\twr_s(cn^\gamma)$ with $c=c'/(4h\Cat_R)^\gamma$.
\end{proof}

\section{Matching bounds for \texorpdfstring{$q=p+1$}{q = p + 1}}\label{sec:sharp}

When $q=p+1$, Lemma~\ref{lem:rank} allows one
coordinate to fail to increase on a shift. We now allow up to $b$
such coordinates. The corresponding set of colors can determine
the colors used at several successive positions on a short cycle.

For $1\le b<q$ and $n\ge1$, let $G_{q,b}(n)$ be the directed
graph on $[n]_0^q$ in which there is an edge from $x$ to $y$ if and only if
\begin{equation}\label{eq:rank-graph}
 \inc(x,y)\ge q-b.
\end{equation}
Recall that $\Sh_d(N)$ is the directed graph whose vertices
are the increasing $d$-tuples in $[N]$ and whose edges are
the shifts $(x_1,\ldots,x_d)\to(x_2,\ldots,x_{d+1})$ with
$x_1<\cdots<x_{d+1}$.
For $d\ge1$, let $\sigma_d(n;q,b)$ denote the largest $N$
for which there exists a homomorphism
\[ f\colon\Sh_d(N)\to G_{q,b}(n). \]
The maximum is finite. Indeed, such a map $f$ colors the
$d$-subsets of $[N]$ with at most $n^q$ vectors. For sufficiently
large $N$, Ramsey's theorem gives a $(d+1)$-set whose $d$-subsets
all have the same image. Its first and last $d$-tuples form
a shift $X\to Y$ with $\inc(f(X),f(Y))=0<q-b$,
contradicting~\eqref{eq:rank-graph}.

Taking $d=k-1$, $q=p+1$, and $b=1$, we deduce from
Lemma~\ref{lem:rank} that
\begin{equation}\label{eq:A-sigma}
 N_k(n;p+1,p)=1+\sigma_{k-1}(n;p+1,1).
\end{equation}

The following lemma extends the rank criterion in
Lemma~\ref{lem:rank} to the setting in which each edge
is assigned a set of colors.

\begin{lemma}\label{lem:sigma-characterization}
For integers $q>b\ge1$ and $d,n,N\ge1$, 
$N\le\sigma_d(n;q,b)$ if and only if we can assign a set
of at most $b$ colors from $[q]$ to each edge of
$\binom{[N]}{d+1}$ so that every $n$-edge tight monotone
path uses all $q$ colors. Moreover, we may require each
assigned set to have size exactly $b$.
\end{lemma}

\begin{proof}
Suppose first that $N\le\sigma_d(n;q,b)$. Restricting a
homomorphism on $\Sh_d(\sigma_d(n;q,b))$ to the $d$-tuples
in $[N]$ gives a homomorphism $f\colon\Sh_d(N)\to G_{q,b}(n)$.
For each shift $X\to Y$, assign to the edge $X\cup Y$
the set
\[
 \{i\in[q]:f(X)_i\ge f(Y)_i\}.
\]
By~\eqref{eq:rank-graph}, this set has size at most $b$.
Along any path avoiding color $i$, the $i$th coordinate
strictly increases at every shift. Since it takes values
in $[n]_0$, such a path has at most $n-1$ edges.
Hence every $n$-edge tight monotone path uses all $q$ colors.

Conversely, suppose that such an assignment exists.
For each $d$-tuple $X$ and each $i\in[q]$, let $f(X)_i$
be the maximum length of a tight monotone path avoiding
color $i$ and ending at $X$, allowing the path of length
zero. By assumption, $f(X)_i\in[n]_0$.
For each shift $X\to Y$, if the set assigned to $X\cup Y$
does not contain $i$, then appending this edge to a longest
such path ending at $X$ gives
$f(Y)_i\ge f(X)_i+1$.
Since each edge is assigned at most $b$ colors, at least
$q-b$ coordinates strictly increase on every shift.
Thus $f$ is a homomorphism from $\Sh_d(N)$ to $G_{q,b}(n)$,
and hence $N\le\sigma_d(n;q,b)$.

Finally, enlarging each assigned set to size $b$ preserves
the property that every $n$-edge tight monotone path uses
all $q$ colors.
\end{proof}

\subsection{Grid points and shift graphs}\label{subsec:grid}

We first construct a large set of grid points such that,
in either direction, at least $S$ coordinates strictly
increase between any two distinct points.
\begin{lemma}\label{lem:moment-set}
For fixed integers $Q\ge2S\ge2$, there exists a constant
$c_{Q,S}>0$ such that, for every $n\ge1$, the grid
$[n]_0^Q$ contains a subset $X$ of size at least
$c_{Q,S}n^{Q-2S+1}$ satisfying $\inc(x,y)\ge S$
for all distinct $x,y\in X$.
\end{lemma}

\begin{proof}
Partition the grid $[n]_0^Q$ according to the values of
the following $2S-1$ sums:
\[
 \sum_{i=1}^Q i^j x_i \qquad (0\le j\le 2S-2).
\]
For each $j$, this sum takes values in
$\{0,1,\ldots,(n-1)\sum_{i=1}^Q i^j\}$, which has size at most
$n\sum_{i=1}^Q i^j$. Put
$c_{Q,S}=\prod_{j=0}^{2S-2}\bigl(\sum_{i=1}^Q i^j\bigr)^{-1}$.
Then there are at most $c_{Q,S}^{-1}n^{2S-1}$ classes.
Let $X$ be a largest class. Then $|X|\ge c_{Q,S}n^{Q-2S+1}$.

Fix distinct $x,y\in X$ and put $z=y-x$. Since
$\sum_{i=1}^Q i^jz_i=0$ for $0\le j\le 2S-2$, we have
\[
 \sum_{i=1}^Q z_i P(i)=0
 \qquad\text{for every polynomial $P$ of degree at most $2S-2$.}
\]
In particular, $\sum_{i=1}^Q z_i=0$. Since $z\ne0$, at least
one $z_i$ is negative. Let $I=\{i\in[Q]:z_i>0\}$. If $|I|<S$,
take $P(t)=\prod_{i\in I}(t-i)^2$. Then $\deg P=2|I|\le 2S-2$.
But $P(i)=0$ for $i\in I$ and $P(i)>0$ for $i\notin I$, so
$\sum_{i=1}^Q z_iP(i)<0$, a contradiction.
Hence $\inc(x,y)=|I|\ge S$.
\end{proof}

We combine the lemma with the Erd\H{o}s--Hajnal coloring of
shift graphs~\cite{EHshift} (see also~\cite{ALR}).
For fixed $L\ge1$ and all sufficiently large $K$, the graph
$\Sh_L(M)$ has a proper $K$-coloring for some
$M\ge \twr_L(c_LK)$, where $c_L>0$.
For $L=1$ take $M=K$ and give the vertices distinct colors. For $L\ge2$, identify the colors of a
proper $2^{\lfloor K/2\rfloor}$-coloring of $\Sh_{L-1}(M)$
with distinct sets obtained by choosing one element from each
of $\lfloor K/2\rfloor$ disjoint pairs in $[K]$.
These sets are distinct and all have size $\lfloor K/2\rfloor$,
so for any two distinct sets, neither is contained in the other.
Color an $L$-tuple by an element of the set assigned to its last
$L-1$ entries that is absent from the set assigned to its first
$L-1$ entries.
On a shift, the first color belongs to the set assigned to the
overlap and the second does not. The bound on $M$ follows by
induction from
\[
 \twr_{L-1}\bigl(c_{L-1}2^{\lfloor K/2\rfloor}\bigr)
 \ge \twr_L(K/3)
\]
for all sufficiently large $K$.

Take $K=\lfloor c_{Q,S}m^{Q-2S+1}\rfloor$ and assign distinct
points of $X\subseteq[m]_0^Q$ from Lemma~\ref{lem:moment-set} to
the $K$ colors. The endpoints of each shift receive distinct points
$x,y$, so $\inc(x,y)\ge S$. By~\eqref{eq:rank-graph}, there is
an edge from $x$ to $y$ in $G_{Q,Q-S}(m)$.
Thus for fixed $L\ge1$ and $Q\ge2S\ge2$, there exists $c>0$
such that for all sufficiently large $m$ we obtain a homomorphism
\begin{equation}\label{eq:point-shift}
 \Sh_L(M)\longrightarrow G_{Q,Q-S}(m)
 \qquad\text{for some } M\ge \twr_L\bigl(c m^{Q-2S+1}\bigr).
\end{equation}

\subsection{Comparing digits of successive maxima}\label{subsec:digits}

Fix integers $t,K\ge2$, $P\ge1$, and $1\le v\le p<Q$.
For each $i\in[P]$ and each ordered pair $(x,y)$ of distinct
elements of $[K]$, fix a list
$A_1(i,x,y),\ldots,A_t(i,x,y)$ of $v$-subsets of $[Q]$.

The following lemma gives sufficient conditions on these
lists to bound the length of a tight monotone path using
at most $p$ colors.

\begin{lemma}\label{lem:digit-count}
Let $m\ge2$ and $1\le g\le P$ be integers.
Suppose that for every $S\in\binom{[Q]}{p}$ there exist
a set $J\subseteq[P]$ with $|J|\le g$ and maps
$f_i\colon[K]\to[m]_0$ for $i\in J$ such that the following
hold for all distinct $x,y\in[K]$.
\begin{enumerate}
\item[\textup{(i)}] For every $i\in J$, if
$A_t(i,x,y)\subseteq S$, then $f_i(x)<f_i(y)$.

\item[\textup{(ii)}] For every $i\in[P]\setminus J$,
we have $\bigcup_{j=1}^{t} A_j(i,x,y)\nsubseteq S$.
\end{enumerate}
Then, for some constant $c>0$ and all sufficiently large $n$,
there exist an integer $M$ and a map $\Phi$ with
\begin{equation}\label{eq:digit-size}
 M\ge cn^{P\log K/(g\log m)},\qquad
 \Phi\colon\binom{U_M}{2t+1}\to\binom{[Q]}{v}.
\end{equation}
When each edge $F$ of the ordered complete $(2t+1)$-uniform
hypergraph on $U_M$ receives the set $\Phi(F)$, every
$n$-edge tight monotone path uses at least $p+1$ colors.
\end{lemma}

\begin{proof}
Let $\ell$ be a positive integer to be chosen later, and put
$M=K^{P\ell}$. Extend the lists periodically in $i$ by setting
$A_j(i,x,y)=A_j(1+((i-1)\bmod P),x,y)$ for $i>P$. Represent each
$a\in[M]$ by writing $a-1$ in base~$K$ with exactly $P\ell$ digits,
allowing leading zeros, and adding one to each digit.
This orders $[M]$ lexicographically by its digits in $[K]$.

To define $\Phi$, consider an edge in $\binom{U_M}{2t+1}$ with
$\delta$-sequence $d_1,\ldots,d_{2t}$. Form the $t+1$ successive block maxima
\[
 w_j=\max\{d_j,\ldots,d_{j+t-1}\}\qquad(1\le j\le t+1).
\]
They cannot all agree, since the first and last blocks are disjoint
and $d_1,\ldots,d_{2t}$ has a unique maximum. Let $i$ be the first
digit at which $w_1,\ldots,w_{t+1}$ do not all agree. If the last
change in digit~$i$ is from $x$ to $y$ between $w_j$ and $w_{j+1}$,
assign the $v$-set $A_j(i,x,y)$ to the edge.

Consider an $L$-edge tight monotone path using at most $p$ colors
under $\Phi$. Choose $S\in\binom{[Q]}{p}$ containing all these
colors, and take $J$ and the maps $f_i$ given by the hypothesis
for this $S$. In each block of $P$
digits, call the positions in $J$ \emph{selected} and the others
\emph{unselected}, counting from the start of the block.
Extend the maps $f_i$ to the selected positions with the same
period $P$. Write $d_1,\ldots,d_{L+2t-1}$ for the
$\delta$-sequence of the path and $w=(w_1,\ldots,w_{L+t})$ for the
sequence of successive block maxima. Two consecutive equal maxima
$w_j=w_{j+1}$ must be attained at
the same $\delta$-entry, since the union of their length-$t$ blocks
has a unique maximum. Therefore no constant interval of $w$ has length
greater than $t$. For $1\le i\le P\ell+1$, let $F_i$ be the
maximum length of an interval of $w$ on which the first $i-1$
digits agree. Then $F_{P\ell+1}\le t$.
For $1\le i\le P\ell$, both bounds below are immediate if $F_i<t$.
Otherwise take an interval $I$ attaining $F_i$, and let $I'$ be the
subinterval obtained by discarding its first $t-1$ terms. In what
follows, a constant interval of digit~$i$ in $I'$ means a maximal
subinterval of $I'$ on which digit~$i$ is constant.

Every change $x\to y$ in digit~$i$ of $I'$ is the last
change of digit~$i$ in the block of $t+1$ maxima ending at the new
term. Since this block lies in $I$, its edge receives $A_t(i,x,y)$.
Thus $A_t(i,x,y)\subseteq S$. If digit~$i$ is selected,
condition~\textup{(i)} gives $f_i(x)<f_i(y)$ at every such change.
Since $f_i$ takes values in $[m]_0$, there are at most
$m$ constant intervals of digit~$i$ in $I'$. Each has length
at most $F_{i+1}$, so $F_i\le mF_{i+1}+t$ after adding back
the discarded terms.

Now consider an unselected digit. Every constant interval
after the first in $I'$ has length less than $t$.
Indeed, suppose such an interval starts at position $a$
and has length at least $t$. Let $x$ and $y$ be the values of
digit~$i$ at positions $a-1$ and $a$, respectively. The change
from $x$ to $y$ is the last change in each of the $t$ windows
\[
 (w_{a-j},\ldots,w_{a-j+t}),\qquad 1\le j\le t.
\]
All these windows lie in $I$, and the change occurs at
position $j$ in the $j$th window. Thus the edge corresponding to
the $j$th window receives $A_j(i,x,y)$. Hence
$\bigcup_{j=1}^{t}A_j(i,x,y)\subseteq S$, contradicting
condition~\textup{(ii)}.

Second, let $[a,b]$ be a constant interval of digit~$i$ in $I'$ with
$a-1,b+1\in I'$. If the digits immediately before and after this
interval are both smaller, then $b-a+1\ge t$. Indeed, pick $j\in[a,b]$
and $z\in[j,j+t-1]$ with $d_z=w_j$. Since the first $i-1$ digits
agree on $I$, we have $w_{a-1},w_{b+1}<w_j=d_z$. Thus position $z$
lies in neither $[a-1,a+t-2]$ nor $[b+1,b+t]$.
As $a\le z\le b+t-1$, we obtain $a+t-1\le z\le b$,
and hence $b-a+1\ge t$.

Combining these two facts, no constant interval in $I'$ other than the
first or the last can be a local maximum. Contracting the constant
intervals therefore yields a sequence in $[K]$ that strictly decreases
and then strictly increases (with either part possibly empty).
Hence $I'$ has at most $2K-1$ constant intervals. The first interval has length at most
$F_{i+1}$, and each of the remaining at most $2K-2$ intervals has
length at most $t-1$. Adding back the $t-1$ discarded terms gives
$F_i\le F_{i+1}+2Kt+t$.

Any $P$ consecutive digit positions contain exactly $|J|\le g$
selected positions. Combining the preceding bounds over these
positions and using $t\le 2Kt+t$ gives
\[
 F_i\le m^{|J|}\bigl(F_{i+P}+P(2Kt+t)\bigr)
 \le m^g\bigl(F_{i+P}+P(2Kt+t)\bigr)
 \qquad(i+P\le P\ell+1).
\]
Since $m^g\ge2$, summing the geometric series over the $\ell$
blocks yields $L+t=F_1\le C m^{g\ell}$ with $C=t+2P(2Kt+t)$.
For all sufficiently large $n$, taking
$\ell=\lfloor\log(n/(2C))/(g\log m)\rfloor\ge1$ gives
$L+t\le n/2<n$. Thus every $n$-edge tight monotone path uses
at least $p+1$ colors under $\Phi$. Moreover,
\[
 M=K^{P\ell}\ge K^{-P}\left(\frac{n}{2C}\right)^{P\log K/(g\log m)}.
\]
Thus~\eqref{eq:digit-size} holds with
$c=K^{-P}(2C)^{-P\log K/(g\log m)}$.
\end{proof}

Combining the digit comparisons of Lemma~\ref{lem:digit-count}
with the grid points of Lemma~\ref{lem:moment-set} gives the
exponential lower bound we need for the step from height two
to height three.

\begin{lemma}\label{lem:active}
Fix integers $t\ge2$ and $v\ge\eta\ge1$, and put $Q=tv+\eta$.
For every real number
$0<\gamma<\frac{Q(v-\eta+1)}{v+\eta}$,
there is a constant $c>0$ such that for all sufficiently large $n$,
\[
 \sigma_{2t}(n;Q,v)\ge 2^{c n^\gamma}.
\]
\end{lemma}

\begin{proof}
Put $w=v+\eta\ge2\eta$. Applying Lemma~\ref{lem:moment-set} to
$[m]_0^w$ with $S=\eta$, we obtain
$K=\lfloor c_{w,\eta}m^{v-\eta+1}\rfloor$ points
$z_1,\ldots,z_K$ with $\inc(z_x,z_y)\ge\eta$ whenever $x\ne y$. Since $v-\eta+1\ge1$, we have
$\log K=(v-\eta+1)\log m+O(1)$ as $m\to\infty$. Thus
$Q\log K/(w\log m)$ tends to $Q(v-\eta+1)/w>\gamma$.
Fix $m\ge2$ large enough that $K\ge2$ and $Q\log K/(w\log m)>\gamma$.

Apply Lemma~\ref{lem:digit-count} with $p=Q-1$, $P=Q$ and $g=w$.
We arrange the lists so that each omitted color affects exactly
$w$ positions in each block of $P=Q$ digits.
For each $i\in[Q]$, let $I_i$ consist of $w$ consecutive colors
starting at $i$ in the cyclic order $1,\ldots,Q,1,\ldots$.
Since $t\ge2$, we have $w=v+\eta<Q$ and
$|[Q]\setminus I_i|=(t-1)v$. Index the coordinates of each $z_x$
by $I_i$ in this order. Fix an ordered partition of
$[Q]\setminus I_i$ into $t-1$ sets of size $v$. For each ordered
pair $(x,y)$ of distinct elements of $[K]$, let
$A_1(i,x,y),\ldots,A_{t-1}(i,x,y)$ be the parts in this order.
Choose an $\eta$-subset $W=W(i,x,y)$ of $I_i$ on which $z_x$
strictly increases to $z_y$, and put $A_t(i,x,y)=I_i\setminus W$.
Since $w-\eta=v$, every set in the list has size $v$.

Every $S\in\binom{[Q]}{Q-1}$ has the form $[Q]\setminus\{b\}$
for some $b\in[Q]$. Take $J=\{i\in[Q]:b\in I_i\}$. The
possible starting colors are $b-w+1,\ldots,b$ in cyclic order,
so $|J|=w$. For each $i\in J$, define $f_i(x)$ to be
the coordinate of $z_x$ indexed by $b$. Then $A_t(i,x,y)\subseteq S$
if and only if $b\in W(i,x,y)$, in which case $f_i(x)<f_i(y)$.
This proves~\textup{(i)}. For $i\in[Q]\setminus J$, we have
$b\in[Q]\setminus I_i=\bigcup_{j=1}^{t-1} A_j(i,x,y)$,
which proves~\textup{(ii)}.

With $m$ and $K$ fixed, Lemma~\ref{lem:digit-count} gives
a constant $c>0$ such that for all sufficiently large $n$
there exist an integer $M\ge cn^{Q\log K/(w\log m)}\ge cn^\gamma$
and a map $\Phi$ as in~\eqref{eq:digit-size}. Under $\Phi$, each
edge receives $v$ colors and every $n$-edge tight monotone path
uses all $p+1=Q$ colors.
Identifying $U_M$ with $[2^M]$ in increasing order, we obtain
from Lemma~\ref{lem:sigma-characterization} that
$\sigma_{2t}(n;Q,v)\ge 2^M\ge 2^{cn^\gamma}$.
\end{proof}

\subsection{Proof of Theorem~\ref{thm:matching}\textup{(i)}}\label{subsec:high-s}

We prove a more general lower bound for $\sigma_d(n;q,b)$ that
allows several coordinates to fail to increase on a shift.
Taking $b=\tau=1$ will give the required lower bound
by~\eqref{eq:A-sigma}.

\begin{theorem}\label{thm:high-ranks}
Fix integers $h\ge2$, $b\ge\tau\ge1$, $s\ge3$, and $1\le\rho\le h$,
and put $q=hb+\tau$ and $d=h(s-1)+\rho$. Then there exists $c>0$
such that for all sufficiently large $n$,
\begin{equation}\label{eq:high-ranks}
 \sigma_d(n;q,b)\ge \twr_s(c n^{\rho b-\tau+1}).
\end{equation}
\end{theorem}

\begin{proof}
We first prove the endpoint case $\rho=h$ for all admissible
parameters. We then use these endpoint bounds, together with
Lemma~\ref{lem:active} at height three, to handle the remaining
residues.

\smallskip\noindent
\emph{The reduction.}
Apply Lemma~\ref{lem:common-step} with the given $h,b,\tau,s,\rho,q$,
with $\gamma=\rho b-\tau+1\ge1$, and with $C_i=B_i$ forming
a partition of $[q]$ of the prescribed sizes. Once we verify
the hypotheses of Lemma~\ref{lem:common-step}, we obtain an
assignment of $b$ colors to each edge such that every $n$-edge
tight monotone path uses all $hb+\tau=q$ colors.
Lemma~\ref{lem:sigma-characterization} then gives~\eqref{eq:high-ranks}.

We need to construct the maps $\phi_{e,\alpha}$ in
Lemma~\ref{lem:common-step} only for short cycles of length $e$
with $\kappa\le e$, where $\kappa$ is defined by~\eqref{eq:cycle-parameters}.
For each such $e$, put
\[
 v=u+\rho,\qquad b'=vb,\qquad \eta=ub+\tau,\qquad Q=tb'+\eta.
\]
Since $s\ge3$, we have $v\le\kappa\le e$. Thus
\eqref{eq:cycle-choice} holds and condition~\textup{(ii)} of
Lemma~\ref{lem:common-step} is vacuous. Moreover,
$b'-\eta=\rho b-\tau\ge0$, so $1\le\eta\le b'$ and
$b'-\eta+1=\gamma$. By~\eqref{eq:cycle-palette},
\[
 |\mathcal C_e|=q-(e-v)tb=(tv+u)b+\tau=Q.
\]
Hence condition~\textup{(i)} asks us to cover all of $\mathcal C_e$.

Take $L_\alpha=L=t(s-1)+1$ for every $1\le\alpha\le v$.
It suffices to find, for each such $e$, a constant $c_e>0$ such
that for all sufficiently large $m$ there is a homomorphism
\begin{equation}\label{eq:joint-map}
 \Sh_{t(s-1)}(M_e)\longrightarrow G_{Q,b'}(m)
 \qquad\text{for some } M_e\ge \twr_{s-1}(c_e m^\gamma).
\end{equation}
Indeed, identify $[Q]$ with $\mathcal C_e$. Since $t(s-1)=L-1$,
\eqref{eq:joint-map} gives $M_e\le\sigma_{L-1}(m;Q,b')$.
By Lemma~\ref{lem:sigma-characterization}, we can assign
exactly $b'=vb$ colors from $\mathcal C_e$ to each
$X\in\binom{[M_e]}{L}$ so that every $m$-edge tight monotone
path uses all $Q$ colors. Split the colors assigned to $X$
in increasing order into $v$ parts of size $b$, and let
$\phi_{e,\alpha}(X)$ be part $v-\alpha+1$ for $\alpha\in[v]$.
Since the $m$ consecutive $L$-tuples of any increasing sequence
of length $m+L-1$ form such a path, the union of all their
parts is $\mathcal C_e$, as required in~\textup{(i)}.

\smallskip\noindent
\emph{The endpoint $\rho=h$.}
For every $e<h$ we have $\kappa\ge h>e$.
For $e=h$ we have $t=1$, $u=0$, $v=h$, $b'=hb$, and
$\eta=\tau$. Thus $Q=hb+\tau\ge2\tau$.
In~\eqref{eq:point-shift} take the shift graph $\Sh_{s-1}(M_h)$
and set $S=\tau$. We obtain~\eqref{eq:joint-map} because
$Q-\tau=b'$ and $Q-2\tau+1=hb-\tau+1$.
This proves~\eqref{eq:high-ranks} for $\rho=h$ simultaneously
for all $s\ge3$, $h\ge2$, and $1\le\tau\le b$.

\smallskip\noindent
\emph{The remaining residues.}
Let $\rho<h$ and consider any $e$ with $\kappa\le e$.
If $t=1$, then $Q=b'+\eta\ge2\eta$ and $Q-\eta=b'$, so
\eqref{eq:point-shift} with shift graph $\Sh_{s-1}(M_e)$ and
$S=\eta$ gives
\eqref{eq:joint-map} with exponent $Q-2\eta+1=\gamma$.
Suppose $t\ge2$. For $s=3$ apply Lemma~\ref{lem:active}
with $b'$ in place of $v$. The exponent $\gamma$ is allowed
since
\[
 \frac{Q(b'-\eta+1)}{b'+\eta}
 =\frac{tb'+\eta}{b'+\eta}\gamma>\gamma.
\]
The resulting bound on $\sigma_{2t}(m;Q,b')$ gives
\eqref{eq:joint-map} since $t(s-1)=2t$ and $\twr_{s-1}=\twr_2$.
For $s\ge4$, apply the endpoint bound just proved with
$(h,b,\tau,\rho,s)$ replaced by $(t,b',\eta,t,s-1)$ (valid since
$t\ge2$, $1\le\eta\le b'$, $s-1\ge3$, and $tb'+\eta=Q$). The
tuple length is $t(s-2)+t=t(s-1)$ and the exponent satisfies
$tb'-\eta+1\ge 2b'-\eta+1>b'-\eta+1=\gamma$. This verifies
\eqref{eq:joint-map} in all cases and completes the proof.
\end{proof}

\begin{remark}
For example, take $h=8$, $b=\tau=1$, $\rho=2$, and $s=3$.
Here $d=18$. On a cycle of length $e=2$ we have $t=4$,
$u=0$, and $v=2$. Thus~\eqref{eq:joint-map} asks for a homomorphism
$\Sh_8(M_2)\to G_{9,2}(m)$. Lemma~\ref{lem:active} allows every
exponent below $6$, so $M_2\ge2^{c_2m^2}$ is possible.
Index $2$ uses positions $2,4,\ldots,18$ and index $1$ uses
positions $1,3,\ldots,17$ in the shifted tuple. Thus both indices
select the same $9$-tuple. Of the two colors assigned to this
tuple, index $2$ uses the smaller and index $1$ the larger.
Two steps later, these nine entries shift by one place in the
selected subsequence.
\end{remark}

\begin{proof}[Proof of Theorem~\ref{thm:matching}\textup{(i)}]
The upper bound follows from Theorem~\ref{thm:general-upper}
with $D=r+1$. For the lower bound, since $k\ge2p+2$ gives $s\ge3$,
take $h=p$, $b=\tau=1$, and $\rho=r$ in Theorem~\ref{thm:high-ranks}
and apply~\eqref{eq:A-sigma}.
\end{proof}

\section{Matching bounds for larger \texorpdfstring{$q$}{q}}\label{sec:palette}

\subsection{Assigning sets of colors to edges}\label{subsec:set-labels}

For larger $q$, we assign a set of colors to each edge so that
every long path uses sufficiently many colors. The next lemma
does this using a family of sets in which any two distinct
members have a large union.

\begin{lemma}\label{lem:set-labels}
Fix integers $t,H\ge2$, $v\ge1$, $0\le u<v$, and $Q>tv+u$.
Let $\mathcal F$ be a family of $K\ge2$ distinct $tv$-subsets
of $[Q]$ such that $|A\cup B|>tv+u$ for all distinct
$A,B\in\mathcal F$. Put
\[
 a=\begin{cases}
 K/2,&H=2,\\
 K-1,&H\ge3.
 \end{cases}
\]
Then there exists a constant $c>0$ such that, for all
sufficiently large $n$, there is an integer
$N\ge\twr_H(cn^a)$ with the following property.
We can assign a set of $v$ colors from $[Q]$ to each edge
of the ordered complete $(tH+1)$-uniform hypergraph on $[N]$
so that every $n$-edge tight monotone path uses more than
$tv+u$ colors.
\end{lemma}

\begin{proof}
Suppose first that $H=2$. Write $K'$ for the base in
Lemma~\ref{lem:digit-count}. We apply that lemma with
$p=tv+u$ and $(K',m,P,g)=(2,2,K,2)$.

We construct the two lists for each $i\in[K]$ as follows.
List the members of $\mathcal F$ as
$S_1,\ldots,S_K$, reading subscripts modulo~$K$ in $[K]$. For each
$i\in[K]$, since $K\ge2$, the sets $S_i$ and $S_{i+1}$ are
distinct. Thus $|S_i\cup S_{i+1}|>tv+u$, giving
$|S_i\setminus S_{i+1}|>u$ and $|S_{i+1}\setminus S_i|>u$. Since
$v\ge u+1$, choose an ordered partition of $S_i$ into $t$ parts
of size $v$ so that the last part contains at least $u+1$ elements
outside $S_{i+1}$. Similarly, choose an ordered partition of $S_{i+1}$
into $t$ parts of size $v$ so that the last part contains at least
$u+1$ elements outside $S_i$. These partitions are chosen separately for each
$i\in[K]$, so a set $S_r$ may be partitioned differently in the
pairs $(S_r,S_{r+1})$ and $(S_{r-1},S_r)$.

For $i\in[K]$ and $j\in[t]$,
let $A_j(i,1,2)$ and $A_j(i,2,1)$ be the $j$th parts of the
partitions of $S_i$ and $S_{i+1}$ chosen for this $i$, respectively.
Thus
\[
 \bigcup_{j=1}^t A_j(i,1,2)=S_i,\qquad
 \bigcup_{j=1}^t A_j(i,2,1)=S_{i+1}.
\]

Fix $S\in\binom{[Q]}{tv+u}$.
By the union condition, $S$ contains at most one member of $\mathcal F$.
If it contains none, take $J=\varnothing$. If it contains $S_r$,
take $J=\{r,r-1\}$, with $r-1$ read modulo~$K$ in $[K]$.
In either case $|J|\le2$. For each $i\in[K]\setminus J$,
neither $S_i$ nor $S_{i+1}$ is contained in $S$, so the two
equalities above give~\textup{(ii)}.

Condition~\textup{(i)} is vacuous if $J=\varnothing$.
Otherwise $|S\setminus S_r|=u$. Each of $A_t(r,2,1)$ and
$A_t(r-1,1,2)$ contains at least $u+1$ elements outside $S_r$,
so neither is contained in $S$. Thus, for $i\in J$, the only
pairs $(x,y)$ satisfying $A_t(i,x,y)\subseteq S$ are $(1,2)$
at $i=r$ and $(2,1)$ at $i=r-1$.
Taking $f_r(1)=f_{r-1}(2)=0$ and $f_r(2)=f_{r-1}(1)=1$
proves~\textup{(i)}.

The exponent in~\eqref{eq:digit-size} is
$P\log K'/(g\log m)=K/2$. Hence Lemma~\ref{lem:digit-count}
gives a constant $c>0$ such that for all sufficiently large $n$
we can take $M\ge cn^{K/2}$ and assign a $v$-subset of $[Q]$
to each edge in $\binom{U_M}{2t+1}$ so that every $n$-edge tight
monotone path uses at least $p+1=tv+u+1$ colors.
Taking $N=2^M$ and identifying $U_M$ with $[N]$ gives
$N\ge \twr_2(cn^{K/2})$, establishing the case $H=2$.

Now suppose $H\ge3$. Apply Lemma~\ref{lem:common-step} with
\[
 (h,b,\tau,s,\rho,q,\gamma)=(t,v,u+1,H,t,Q,K-1).
\]
Indeed, $1\le u+1\le v$, $Q\ge tv+u+1$, and $d=t(H-1)+t=tH$.
In $[Q]$ choose pairwise disjoint sets $B_0,\ldots,B_t$,
the first $t$ of size $v$ and the last of size $u+1$, and take
$C_i=B_i$ (these sets need not exhaust $[Q]$).

For $e<t$ we have $\kappa\ge\rho=t>e$. For $e=t$, writing the
parameters of~\eqref{eq:cycle-parameters} and~\eqref{eq:cycle-choice}
with primes to distinguish them from $t,u,v$, we have quotient
$t'=1$, remainder $u'=0$, and $\kappa=t=e$. Both bounds
in~\eqref{eq:cycle-choice} equal $t$, so $v'=t$. Also, $L=t'(H-1)+1=H$.
For every $\alpha\in[t]$ we have $\alpha+e>u'+\kappa=t$,
so $L_\alpha=L=H$. Thus $\mathcal C_t=[Q]$, condition~\textup{(ii)} of
Lemma~\ref{lem:common-step} is vacuous, and the union size
required in~\textup{(i)} is $(t'v'+u')b+\tau=tv+u+1$.

By~\eqref{MS-b} and~\eqref{eq:tower-minus-one}, there exists
a constant $c_0>0$ such that for all sufficiently large $m$,
$M_t=N_H(m;K)-1\ge\twr_{H-1}(c_0m^{K-1})$.
By the definition of $N_H(m;K)$, we can assign a member of
$\mathcal F$ to each $X\in\binom{[M_t]}{H}$ so that no $m$-edge
path receives the same member on every edge.
Fix an ordered partition of each member into $t$ parts of size $v$.
If $X$ receives $A\in\mathcal F$, let $\phi_{t,\alpha}(X)$ be
part $t-\alpha+1$ of $A$ for each $\alpha\in[t]$.
On any increasing sequence of $m+H-1$ elements the $m$
consecutive $H$-tuples receive at least two distinct members
of $\mathcal F$. For each tuple the $t$ indices together recover
all $tv$ colors in its assigned set. The union therefore has size
greater than $tv+u$. This verifies condition~\textup{(i)}.
Lemma~\ref{lem:common-step} now gives the result with exponent $K-1$.
\end{proof}

\subsection{Proof of Theorem~\ref{thm:matching}\textup{(ii)}}
\label{subsec:largeq}

The upper bound follows from Theorem~\ref{thm:general-upper}.
For the lower bound, since $k\ge2p+2$, we have $s\ge3$.
Suppose that $s+r\ge p+1$ or that $q$ is sufficiently
large in terms of $p$. Apply
Lemma~\ref{lem:common-step} with
\[
 h=p,\qquad b=\tau=1,\qquad \rho=r,\qquad
 \gamma=D-1,\qquad D=\binom{q-p+r}{r}.
\]
Then $d=k-1$, and since $b=1$, each edge in $\binom{[N]}k$
receives a single color. Use $\mathcal C=\{0,\ldots,q-1\}$ and
partition the colors
in $\{p+1,\ldots,q-1\}$ as evenly as possible into $p+1$ sets
$A_0,\ldots,A_p$, allowing empty sets. Take
$B_i=\{i\}$ and $C_i=\{i\}\cup A_i$ for $0\le i\le p$.

We need only consider short cycles of length $e$ for which
\[
 p=te+u,\qquad 0\le u<e,\qquad \kappa=(s-2)u+r\le e.
\]
For each such $e$, we choose $v$ as in~\eqref{eq:cycle-choice}
and a constant $c_e>0$ such that for all sufficiently large $m$
we can take $M_e\ge\twr_{s-1}(c_e m^{D-1})$ and construct the maps
$\phi_{e,\alpha}$ required by Lemma~\ref{lem:common-step}.
Since $b=1$, we specify each $\phi_{e,\alpha}(X)$ by giving
its unique color.
By~\eqref{eq:cycle-palette} the number of available colors is
\[
 Q=|\mathcal C_e|=q-t(e-v)=tv+u+(q-p).
\]
Except in Case~3 below, take $L_\alpha=L=t(s-1)+1$ for
$1\le\alpha\le v$. To define the maps, we assign a set of $v$
colors from $\mathcal C_e$ to each $X\in\binom{[M_e]}{L}$.
Let $\phi_{e,\alpha}(X)$ consist of the $(v-\alpha+1)$st smallest
color in this set. The $v$ indices together recover the entire set.
Thus condition~\textup{(i)} of Lemma~\ref{lem:common-step} requires
the union of the sets assigned to the $m$ consecutive $L$-tuples
of every $m$-edge path to have size at least $tv+u+1$.

\medskip\noindent
{\bf Cycles of length $e=p$.}
Here $t=1$, $u=0$, $\kappa=r$, and $L=s$. Take $v=r$.
At each index $\alpha>r$ we use the fixed color $\alpha-1$.
The remaining $q-p+r$ colors give exactly $D$ distinct $r$-sets.
By~\eqref{MS-b} and~\eqref{eq:tower-minus-one}, there exists
a constant $c_e>0$ such that for all sufficiently large $m$,
$M_e=N_s(m;D)-1\ge\twr_{s-1}(c_e m^{D-1})$.
Assign one of these $r$-sets to each increasing
$s$-tuple in $[M_e]$ so that every $m$-edge path receives at least
two distinct sets. Their union has size at least $r+1$. This proves
\textup{(i)}, and \textup{(ii)} is vacuous since $v=\kappa$.

For example, take $p=4$, $r=2$, $s=3$, and $q=6$. On a cycle of
length four, indices $4,3$ receive colors $3,2$. If the
$\delta$-sequence at index~$2$ is $x=(x_1,\ldots,x_{10})$, the
selected tuple is $(x_2,x_6,x_{10})$. At index~$1$ the same entries
occupy positions $1,5,9$ in the shifted tuple. These two steps
supply the two colors of a pair from $\{0,1,4,5\}$, so two
distinct pairs together with colors $3,2$ give at least five colors.

\medskip\noindent
{\bf Cycles of other lengths.}
Suppose $e<p$. On a ground set of size
$a$, let $\mathcal F$ be a maximal family of $z$-sets whose
pairwise intersections have size less than $w$ ($1\le w\le z\le a$).
By maximality, every $z$-set shares at least $w$ elements with
some member of $\mathcal F$. Each member of $\mathcal F$ contains
$\binom zw$ subsets of size $w$, and each $w$-set lies in
$\binom{a-w}{z-w}$ sets of size $z$. Using
$\binom az/\binom{a-w}{z-w}=\binom aw/\binom zw$ gives
\begin{equation}\label{eq:largeq-packing}
 \binom az\le |\mathcal F|\binom zw\binom{a-w}{z-w},
 \qquad
 |\mathcal F|\ge\frac{\binom aw}{\binom zw^2}.
\end{equation}

\smallskip\noindent
\emph{Case 1. $t\ge2$.}
Take $v=u+r$. Since $s\ge3$, we have $v\le\kappa\le e$, so
\eqref{eq:cycle-choice} holds. Condition~\textup{(ii)} is vacuous.
Since $0\le u<v$ and $Q>tv+u$, Lemma~\ref{lem:set-labels} with
$H=s-1\ge2$ reduces the problem to finding a family $\mathcal F$
of $K$ sets of size $tv$ in $\mathcal C_e$ whose pairwise unions
have size greater than $tv+u$, with $K/2\ge D-1$. Since $D\ge2$,
this also ensures $K-1\ge K/2\ge D-1$.

If $u=0$, take all $K=\binom{q-p+tr}{tr}$ subsets of size $tr=tv$.
Any two distinct sets have union larger than $tr$. Set
$f(i)=\binom{q-p+i}{i}$. The differences
$f(i)-f(i-1)=\binom{q-p+i-1}{q-p-1}$ are nondecreasing in $i$, so
each consecutive block of $r$ differences sums to at least the
first block $f(r)-f(0)=D-1$. Summing over all $t$ blocks gives
$K-1=f(tr)-f(0)\ge t(D-1)\ge 2(D-1)$, whence $K/2\ge D-\frac12>D-1$.

If $u>0$, then $p\ge3$ and $e\le p/2$, so $s+r\ge p+1$ would
imply $\kappa\ge s-2+r\ge p-1>e$, contradicting $\kappa\le e$.
Hence $q$ is sufficiently large in terms of $p$. Applying
\eqref{eq:largeq-packing} with $a=Q$, $z=tv$, and $w=tv-u$ gives
sets whose pairwise intersections are smaller than $tv-u$ and
hence whose pairwise unions exceed $tv+u$. Because
$w=tr+(t-1)u>r$ and $D=O_p(q^r)$, the resulting family has size
$K=\Omega_p(q^w)$, which satisfies $K/2\ge D-1$ for large $q$.

In either case, apply Lemma~\ref{lem:set-labels} with $m$ in
place of $n$ and $[Q]$ identified with $\mathcal C_e$. Since
$tH+1=t(s-1)+1=L$ and both $K/2$ and $K-1$ are at least $D-1$,
there is a constant $c_e>0$ such that for all sufficiently large
$m$ we can take $M_e\ge\twr_{s-1}(c_e m^{D-1})$ and assign
a set of $v$ colors from $\mathcal C_e$ to each increasing
$L$-tuple in $[M_e]$ so that every $m$-edge path uses at least
$tv+u+1$ colors. This proves condition~\textup{(i)}.

\smallskip\noindent
\emph{Case 2. $t=1$ and $\kappa<e$.}
Here $u=p-e\ge1$, and $s-2+r\le\kappa<e\le p-1$ forces $s+r\le p$,
so $q$ is again sufficiently large in terms of $p$. Take
$v=u+r+1$. Since $\kappa\ge u+r$ and $u\ge1$, we have
$v\le\kappa+1\le e$ and $v\le u+\kappa$, as required
in~\eqref{eq:cycle-choice}. Since $v\le\kappa+1$, condition~\textup{(ii)} can apply
only at $\alpha=v$. To ensure this condition, we choose all
$v$ colors for each $L$-tuple from
$A_{v-1}\subseteq C_{v-1}\cap\mathcal C_e$.
Indeed, only colors in $\{0,\ldots,p\}$ were removed from
$\mathcal C$ in~\eqref{eq:cycle-palette}, and
\[
 |A_{v-1}|\ge\left\lfloor\frac{q-p-1}{p+1}\right\rfloor
 \ge\frac{q}{2(p+1)}
\]
for large $q$. Applying~\eqref{eq:largeq-packing} with
$a=|A_{v-1}|$, $z=v$, and $w=v-u=r+1$ gives
$\Omega_p(q^{r+1})$ sets whose pairwise unions have size
greater than $2v-w=v+u$. Since $D=O_p(q^r)$, we may choose
$D$ of them for large $q$. As in the case $e=p$, take
$M_e=N_s(m;D)-1$. Since $L=s$, we can assign one of these
$v$-sets to each increasing $s$-tuple in $[M_e]$ so that every
$m$-edge path receives at least two distinct sets.
Their union has size at least $v+u+1=tv+u+1$.
This proves condition~\textup{(i)}.

\Needspace{5\baselineskip}
\smallskip\noindent
\emph{Case 3. $t=1$ and $\kappa=e$.}
Here $u=p-e\ge1$, $d=es+u$, and $L=s$. Take $v=e$, which
satisfies~\eqref{eq:cycle-choice} since $u+r\le\kappa=e$.
Take $L_\alpha=s$ for $u<\alpha\le e$ and $L_\alpha=s+1$ for
$1\le\alpha\le u$. The latter choice is allowed since
$\alpha+e\le u+\kappa$ for $\alpha\le u$.
All $q$ colors are available and condition~\textup{(ii)} is vacuous.
Put $r'=e-u=(s-3)u+r\ge r$, so $p=r'+2u$.

Fix disjoint $u$-subsets $S_+$ and $S_-$ of $\mathcal C$.
The remaining $q-2u=q-p+r'$ colors give
\[
 \binom{q-p+r'}{r'}=\binom{q-p+r'}{q-p}
 \ge\binom{q-p+r}{q-p}=D
\]
distinct $r'$-sets. Choose $D$ of them and fix a linear order on
these sets. By~\eqref{MS-b} and~\eqref{eq:tower-minus-one},
there exist constants $c_0,c_e>0$ such that for all sufficiently
large $m$, with $\ell=\lceil m/D\rceil$, we have
\[
 M_e=N_s(\ell;D)-1\ge \twr_{s-1}(c_0\ell^{D-1})
 \ge \twr_{s-1}(c_e m^{D-1}).
\]
Indeed, we may take $c_e=c_0/D^{D-1}$ since $\ell\ge m/D$.
By the definition of $N_s(\ell;D)$, we can assign one of the $D$
sets to each $s$-subset of $[M_e]$ so that no $\ell$-edge path
receives the same set on every edge.

For $u<\alpha\le e$ and $X\in\binom{[M_e]}{s}$, let
$\phi_{e,\alpha}(X)$ consist of the $(e-\alpha+1)$st smallest
color in the set assigned to $X$. These $e-u=r'$ indices
together recover that set.

For $1\le\alpha\le u$ and $X\in\binom{[M_e]}{s+1}$,
compare the sets assigned to the first and last $s$ elements
of $X$. If the second set equals or follows the first in the
fixed linear order, let $\phi_{e,\alpha}(X)$ consist of the
$(u-\alpha+1)$st smallest color of $S_+$. Otherwise use the
corresponding color of $S_-$.

Consider the $m$ consecutive $s$-tuples in an increasing sequence
of $m+s-1$ entries. If the sequence of assigned sets were
nondecreasing or nonincreasing in this order, the tuples
receiving any one set would form a single consecutive block.
Each block has length at most $\ell-1$ by construction, so
there would be at most
$D(\ell-1)<m$ tuples. Hence among the $m-1$ comparisons there
are both a strict increase and a strict decrease.
The $m-1$ comparisons correspond to the $m-1$ consecutive
$(s+1)$-tuples. Thus the indices $1\le\alpha\le u$ supply
all of $S_+\cup S_-$, while the indices $u<\alpha\le e$ supply
at least $r'+1$ further colors from two distinct $r'$-sets.
Thus we obtain at least $2u+r'+1=p+1$ colors, as required in
\textup{(i)}.

\smallskip\noindent
\emph{Completion of the proof.}
In both applications of~\eqref{eq:largeq-packing} we have
$w\ge r+1$. The parameters $e,r,t,v,u$ are bounded by $p$,
and $z,w$ are determined by these parameters. Thus the finitely
many thresholds needed for the two applications of~\eqref{eq:largeq-packing}
can be bounded by one integer $q_0(p)$ independent of $s$ and $k$.
Lemma~\ref{lem:common-step} now gives a $q$-coloring
on at least $\twr_s(cn^{D-1})$ vertices in which every $n$-edge
path uses at least $p+1$ colors. This proves the lower bound.
\qed

\section{Concluding remarks}\label{sec:remarks}

We have determined the tower height of $N_k(n;q,p)$ for all
fixed $q>p\ge1$ and $k\ge2$. A natural next question is
whether the exponent $D-1$ in Theorem~\ref{thm:general-upper}
is always optimal.

For $p=1$, optimality follows from~\eqref{MS-b}.
For $p\ge2$ and $s\ge3$, Theorem~\ref{thm:matching} establishes
optimality whenever $q=p+1$, $s+r\ge p+1$, or $q\ge q_0(p)$.
Since $r\ge1$, this covers every $s\ge\max\{3,p\}$ and hence
every $s\ge3$ when $p=2$ or $p=3$. At heights $s\ge3$, only
finitely many pairs $(q,k)$ remain for each fixed $p$.

\begin{problem}\label{prob:matching-all-parameters}
Let $p\ge4$ be a fixed integer. For fixed integers
$p+2\le q<q_0(p)$, $3\le s\le p-1$, and $1\le r\le p-s$,
is it true that
\[
 N_{p(s-1)+r+1}(n;q,p)
 =\twr_s\bigl(\Theta(n^{D-1})\bigr),
\]
where $D=\binom{q-p+r}{r}$?
\end{problem}

At height two, corresponding to $p+2\le k\le2p+1$,
the gap between our upper and lower bounds is more
substantial. For $q=p+1$ and $r=1$,
Corollary~\ref{cor:height-two} gives $N_{p+2}(n;p+1,p)=2^{\Theta(n)}$.
It would be interesting to determine whether the upper
bound is sharp throughout this interval.

\begin{problem}\label{prob:height-two}
For fixed integers $q>p\ge2$ and $1\le r\le p$, is it true
that
\[
 N_{p+r+1}(n;q,p)=2^{\Theta(n^{D-1})},
\]
where $D=\binom{q-p+r}{r}$?
\end{problem}

At the upper endpoint $k=2p+1$, where $D=\binom qp$,
we have obtained further evidence for
Problem~\ref{prob:height-two}. By adapting the constructions
in this paper, we can show that
\[
 N_5(n;q,2)=2^{\Theta(n^{\binom q2-1})}
 \quad\text{for every fixed }q\ge3,
 \qquad
 N_7(n;4,3)=2^{\Theta(n^3)}.
\]
The proofs of these results will appear in a subsequent paper.

In particular, $N_5(n;3,2)=2^{\Theta(n^2)}$.
Together with Theorem~\ref{thm:matching}\textup{(ii)},
the first of these results determines the optimal exponent
for every fixed $q\ge3$ and $k\ge5$ when $p=2$.

At the minimum palette $q=p+1$,
Problem~\ref{prob:height-two} reduces to determining whether
\[
 N_{p+r+1}(n;p+1,p)=2^{\Theta(n^r)}.
\]
The first remaining case is $p=3$ and $r=2$, for which
our bounds give
\( 2^{\Omega(n)}\le N_6(n;4,3)\le2^{O(n^2)}. \)
For larger palettes, the problem remains open even for
$p=2$, $q=4$, and $k=4$. In this case,
Corollary~\ref{cor:all-height} and
Theorem~\ref{thm:general-upper} give
\( 2^{\Omega(n)}\le N_4(n;4,2)\le2^{O(n^2)}. \)
In either case, even a lower bound of the form
$2^{\Omega(n^{1+\varepsilon})}$ for some $\varepsilon>0$
would be of interest.

\section*{Declaration on the use of AI}

The authors developed the main ideas and the overall proof
strategy of this paper and wrote most of the initial draft.
In that initial draft, the authors proved the main lower bound
confirming the conjecture of Choi, Lee, and Tran: $p+1$ colors
already force the full tower height with a linear argument
(Theorem~\ref{thm:all-lower}). When expanding the paper beyond
this initial result, ChatGPT was used to work out the detailed
upper-bound argument within the framework proposed by the
authors. For the lower bounds, the main constructions and proofs
were developed by the authors. ChatGPT assisted in analyzing the
structure of the Cartesian trees and in developing and checking
some additional lower-bound constructions and their proofs. AI
tools were also used to help polish the manuscript. The authors
take full responsibility for the mathematical content of the
paper.

\end{document}